\documentclass[11pt,a4paper]{article}
\usepackage[margin=25mm]{geometry}
\usepackage[T1]{fontenc}
\usepackage{lmodern}
\usepackage{amsmath,amssymb,amsthm}
\usepackage[hidelinks]{hyperref}
\hypersetup{pdftitle={Sharp Saint-Venant inequalities for clamped plates under tension and compression},pdfauthor={Hesam Mortazavi}}
\newtheorem{theorem}{Theorem}
\newtheorem{proposition}[theorem]{Proposition}
\newtheorem{lemma}[theorem]{Lemma}
\newtheorem{corollary}[theorem]{Corollary}
\newcommand{\dv}{\operatorname{div}}
\newcommand{\dd}{\,\mathrm d}
\newcommand{\R}{\mathbb R}
\newcommand{\T}{\mathcal T}
\newcommand{\D}{\mathcal D}
\newcommand{\LL}{\mathcal L}
\title{Sharp Saint-Venant inequalities for clamped plates\\ under tension and compression}
\author{Hesam Mortazavi\\[3pt]
{\normalsize University of Washington}\\
{\normalsize\texttt{hesamm93@uw.edu}}}
\date{Preprint, version of 31 December 2026}
\begin{document}
\maketitle
\begin{abstract}
A clamped plate occupies an open set of given volume in $\R^n$. It carries a transverse load of intensity at most one and an isotropic in-plane stress. We prove that the compliance is largest for the ball under uniform load. This holds for loads of either sign, for all tensions in every dimension $n\ge2$, and for all compressions below the buckling load of the ball if $n\le16$. For compression this proves a conjecture of Ashbaugh, Bucur, Laugesen and Leylekian in these dimensions. The same bound holds for the total absolute deflection, and we determine the cases of equality. The proof compares the energy of a deflection $v$ with a first-order functional of a function of $|v|$ and $|\nabla v|$ that can be symmetrized. The comparison is calibrated by the deflections of all clamped balls. Without in-plane stress it is elementary. Under tension it is reduced to the positivity of eight polynomials in three variables, uniformly in the dimension, which we check in exact arithmetic. Under compression it is reduced to three inequalities between Bessel functions on a triangle, which we verify with ball arithmetic. If the compression tends to the buckling load, we recover the buckling inequality of P\'olya and Szeg\H{o} for $n\le16$. In the plane we also prove a quadratic deficit in terms of the Fraenkel asymmetry, uniformly on compact intervals of the stress.
\end{abstract}

\section{Introduction}
Among all membranes of given area the circular one has the largest compliance under a uniform load; this is Saint-Venant's inequality \cite{ps}. For a clamped plate the question is more delicate. The deflection can change its sign even if the load does not, and it cannot be symmetrized within the clamped class. Let $\Omega\subset\R^n$, $n\ge2$, be an open set of finite positive volume $m$ and let $\rho$ be a measurable load with $|\rho|\le1$. We consider the deflection $u_\rho\in H^2_0(\Omega)$ that solves
\[
 \Delta^2u-\tau\Delta u=\rho\quad\text{in }\Omega ,
\]
where $\tau\in\R$ is an isotropic in-plane stress, tensile for $\tau>0$ and compressive for $\tau<0$. The compliance is $\int\rho u_\rho$. For $\rho=1$ it is the mean deflection. Ashbaugh, Bucur, Laugesen and Leylekian \cite[p.~2]{abll} study the problem for $\tau\le0$ and conjecture that at prescribed volume the compliance is largest for the ball under the load $\rho=1$.

The natural limit of the problem is the buckling load of the ball. Let $B_m$ be the ball of volume $m$, let $R_m$ be its radius, and put
\[
 \Lambda_m=\frac{j_{n/2,1}^2}{R_m^2} ,
\]
where $j_{n/2,1}$ is the first positive zero of the Bessel function $J_{n/2}$. When $\tau$ decreases to $-\Lambda_m$, the compliance of the ball tends to infinity. We show that the ball is optimal up to this limit if $n\le16$, and for all tensions in every dimension.

Put $E_\tau(v)=\int(|\Delta v|^2+\tau|\nabla v|^2)$. For $\tau>-\Lambda_m$ let $U$ be the deflection of $B_m$ under the load $1$ and let $K_\tau=\int_{B_m}U$. For example,
\[
 K_0=\frac{|\partial B_1|\,R_m^{n+4}}{n^2(n+2)^2(n+4)},\qquad
 K_{-\sigma}=\frac{|B_1|}{n\,\sigma^{(n+4)/2}}\Bigl(\frac{R^{n+1}J_{n/2+1}(R)}{J_{n/2}(R)}-\frac{R^{n+2}}{n+2}\Bigr),\quad R=\sqrt\sigma R_m ,
\]
for $0<\sigma<\Lambda_m$. Removing a closed set of $H^2$-capacity zero from an open set does not change $H^2_0$ \cite{ah}. If $n\le3$, only the empty set has $H^2$-capacity zero.

\begin{theorem}\label{main}
Let $\Omega\subset\R^n$, $n\ge2$, be an open set of volume $0<m<\infty$ and let $\tau>-\Lambda_m$. Suppose that $\tau\ge0$ or $n\le16$. Then $E_\tau$ is coercive on $H^2_0(\Omega)$, and for all measurable loads with $|\rho|\le1$
\[
 \int_\Omega\rho u_\rho\le K_\tau,\qquad\int_\Omega|u_\rho|\le K_\tau .
\]
Equality holds in one of these inequalities if and only if, up to a translation, $\Omega=B_m\setminus N$ with a relatively closed set $N$ of $H^2$-capacity zero and $\rho=1$ or $\rho=-1$ almost everywhere. Moreover
\begin{equation}\label{quot}
 \Big(\int_\Omega|v|\Big)^2\le K_\tau\,E_\tau(v)\qquad\text{for all }v\in H^2_0(\Omega).
\end{equation}
Apart from $v=0$, equality in \eqref{quot} holds precisely on the same domains for nonzero scalar multiples of the translated $U$, independently of $\rho$.
\end{theorem}
In dimensions $2$ through $16$, since $E_\tau\ge0$ on $H^2_0(\Omega)$ for all $\tau>-\Lambda_m$, the limit $\tau\to-\Lambda_m$ gives the following inequality.
\begin{corollary}\label{buckling}
If $2\le n\le16$ and $\Omega\subset\R^n$ is an open set of volume $m$, then $\int|\Delta v|^2\ge\Lambda_m\int|\nabla v|^2$ for all $v\in H^2_0(\Omega)$.
\end{corollary}

\paragraph{Known results.} For $\tau=0$ the uniform load was treated in all dimensions in \cite[Theorem~2.1]{abll}, and loads of variable sign in \cite[Theorem~5.1]{abll} for $n\le2$ and by He \cite{he} for $n\ge3$. Ibrahim \cite{ibr} compares a square-integrable load with its rearrangement: for loads of any sign in the plane and on the two-sphere, and for nonnegative loads on space forms of any dimension. For $\tau>0$ and the uniform load the inequality is due to Freitas and Leylekian \cite[Theorem~B]{fl}, who leave the cases of equality open. Loads of variable sign seem not to have been considered for $\tau>0$. For $\tau<0$ the only result we know is \cite[Theorem~2.3]{abll}: the uniform load in the plane for sufficiently small compression. The authors note that their proof fails for $n\ge3$.

Corollary~\ref{buckling} is a conjecture of P\'olya and Szeg\H{o} \cite{ps}. Proofs are given in the recent preprints of Tang and Zhang \cite{tz} for $n=2$ and of Dai, Sun and Zhang \cite{dsz,dsz2} for all $n\ge2$. See also the independent proof by S.~Zhang \cite{zh}, including equality. In dimensions $2$ through $47$ the comparison in \cite{dsz} with the Dirichlet eigenvalue of the same domain is stronger than our corollary. We do not use these results. The eigenvalue problem for vibrating plates under tension is a different question; see Section~\ref{sec:remarks}. Theorem~\ref{main} connects the inequality of \cite{abll} at $\tau=0$ with the buckling inequality.

\paragraph{Method.} Level-set methods, which go back to Talenti \cite{talenti}, work well if the gradient term in $E_\tau$ is positive and the load has one sign. Under compression this term has to be bounded from above, and for deflections of two signs the bound is not sharp. We use a different comparison, which was developed for eigenvalues. Tang and Zhang \cite{tz} map $v$ to a function $f(v,|\nabla v|)$ and show that the buckling functional of $v$ controls the functional $\int(|\nabla f|^2-cf^2)$ of a membrane, to which the Faber--Krahn inequality applies. In high dimensions such a comparison is not available. Dai, Sun and Zhang \cite{dsz2} and, independently, S.~Zhang \cite{zh} replace the membrane by a nonlinear energy of $f$ and $|\nabla f|$, which can still be symmetrized and which they reconstruct from the buckling mode of the ball after the choice of a divergence term.

We extend this idea to the load problem. In the eigenvalue problems all functionals are homogeneous, and the mode of one ball determines the energy. The load destroys the homogeneity, and the comparison has to be exact for the deflections of the clamped balls of all radii. They depend on two parameters, the distance $r$ from the centre and the radius $R$, and the conditions of equality are contained in a one-form on the triangle $0<r<R$, whose integral curves are the level curves of $f$. This is explained in Section~\ref{sec:cal}, where the theorem is reduced to a few inequalities between functions of $r$ and $R$. For $\tau=0$ these functions are algebraic, and Section~\ref{sec:zero} contains a short proof in all dimensions. For $\tau>0$ no divergence term with second derivatives is needed. The dimension enters only through two quantities that can be estimated by a differential equation, and the remaining inequalities are polynomial (Section~\ref{sec:tension}). For $\tau<0$ the divergence term is essential. We choose it by one formula for all dimensions up to $16$, and prove the inequalities by ball arithmetic (Section~\ref{sec:comp}).

In the plane, equality can be quantified. For a set $\Omega\subset\R^2$ of area $\pi$ let $\mathcal A(\Omega)=\inf_{x}|\Omega\,\triangle\,(x+B_1)|/\pi$ be its Fraenkel asymmetry.
\begin{theorem}\label{quant}
For every compact interval $I\subset(-j_{1,1}^2,\infty)$ there exists $c_I>0$ such that for all $\tau\in I$, all open sets $\Omega\subset\R^2$ of area $\pi$ and all $v\in H^2_0(\Omega)$
\[
 E_\tau(v)-\frac{1}{K_\tau}\Big(\int |v|\Big)^2
 \ \ge\ c_I\,\mathcal A(\Omega)^2\int|\nabla v|^2 .
\]
\end{theorem}
The constant is not explicit. The proof in Section~\ref{sec:stability} combines Theorem~\ref{main} with compactness and a calculation of the boundary term for sets that are close to the disk in measure.

\section{Setting}\label{sec:setting}
Let $H^2_0(\Omega)$ be the closure in $H^2(\R^n)$ of the smooth functions with compact support in $\Omega$. The set $\Omega$ need not be bounded. On this space $\int|\Delta v|^2=\int|D^2v|^2$, and by the Faber--Krahn inequality, applied to $v$ and to its derivatives, this is the square of an equivalent norm. If $E_\tau$ is coercive on $H^2_0(\Omega)$, the deflection $u_\rho$ is the solution of
\[
 \int_\Omega(\Delta u_\rho\,\Delta v+\tau\,\nabla u_\rho\cdot\nabla v)
 =\int_\Omega\rho v\qquad\text{for all }v\in H^2_0(\Omega).
\]
Capacity always means the capacity associated with $H^2(\R^n)$. Every $v\in H^2(\R^n)$ has a quasi-continuous representative, which is unique up to a set of capacity zero, and for $v\in H^2_0(\Omega)$ it vanishes outside $\Omega$ up to a set of capacity zero; see \cite{ah}.

All results on $E_\tau$ follow from the inequality
\begin{equation}\label{goal}
 2\int_\Omega|v|-E_\tau(v)\le K_\tau\qquad\text{for all }v\in H^2_0(\Omega).
\end{equation}
Indeed, apply it to $tv$. If $E_\tau(v)\le0$ and $v\ne0$, the left side is unbounded for $t\to\infty$, so $E_\tau(v)>0$, and optimization in $t$ gives \eqref{quot}. If $E_\tau$ is coercive, then
\[
 \int\rho u_\rho=E_\tau(u_\rho)\le\int|u_\rho|\le\sqrt{K_\tau E_\tau(u_\rho)} ,
\]
and both bounds follow. If equality holds in one of them, then $\int|u_\rho|=E_\tau(u_\rho)=K_\tau$, so equality holds in \eqref{goal} for $v=u_\rho$, and $\rho u_\rho=|u_\rho|$ almost everywhere. The duality between the two problems is used in the same way in \cite[eq.~(14)]{ray}.

For $\tau\ge0$ the form $E_\tau$ is coercive. If \eqref{goal} holds for some $\tau'<\tau<0$ in place of $\tau$, then $E_{\tau'}\ge0$ and $E_\tau(v)\ge(1-\tau/\tau')\int|\Delta v|^2$, so $E_\tau$ is coercive.

\section{Calibration by the deflections of balls}\label{sec:cal}
\subsection{The states of the balls}
By a dilation we may assume that $\tau=-\varepsilon$ with $\varepsilon\in\{-1,0,1\}$. We put $k=j_{n/2,1}$ for $\varepsilon=1$ and $k=\infty$ for $\varepsilon\in\{-1,0\}$. Let $\nu=\frac n2$ and $\ell=n-1$. For $0<R<k$ let $u_R$ be the solution of $\Delta^2u+\varepsilon\Delta u=\frac n2$ in the ball $B_R$ with clamped boundary. This normalization of the load is convenient. The function $\Delta u_R+\varepsilon u_R$ has the radial derivative $r/2$, and one obtains
\begin{equation}\label{uR}
 u_R=\frac{(R^2-r^2)^2}{16(n+2)}\quad(\varepsilon=0),\qquad
 -u_R'=\frac{\varepsilon r}2\Bigl(\frac{a_\varepsilon(r^2/4)}{a_\varepsilon(R^2/4)}-1\Bigr)\quad(\varepsilon=\pm1),
\end{equation}
where
\[
 a_\varepsilon(x)=\sum_{i\ge0}\frac{(-\varepsilon x)^i}{i!\,(\nu+1)(\nu+2)\cdots(\nu+i)} .
\]
So $a_1(r^2/4)$ and $a_{-1}(r^2/4)$ are the functions $r^{-\nu}J_\nu(r)$ and $r^{-\nu}I_\nu(r)$ up to a constant factor.

On the triangle $\T=\{0<r<R<k\}$ we consider the functions
\[
 u=u_R(r),\qquad z=-u_R'(r),\qquad X=u_R''(r) .
\]
Subscripts $r$ and $R$ denote partial derivatives of functions on $\T$. The differential equation gives $(\Delta u)_r=\varepsilon z+r/2$, hence
\begin{equation}\label{state}
 u_r=-z,\qquad z_r=-X,\qquad X_r=\varepsilon z+\frac r2-\frac{\ell X}r-\frac{\ell z}{r^2} .
\end{equation}
We shall see that $(r,R)\mapsto(u,z)$ is a diffeomorphism of $\T$ onto $(0,\infty)^2$. A function on $\T$ is then the same as a function of $(u,z)\in(0,\infty)^2$. For the partial derivatives with respect to these variables we write $f_v$ and $f_z$. By \eqref{state}
\begin{equation}\label{chain}
 f_r=-zf_v-Xf_z .
\end{equation}

Let $G$ be an analytic function of $r^2$ and $R^2$ that is defined near the closure of $\T$ (for $\varepsilon\ne1$ we shall take $G=0$), and put
\begin{gather}
 C=z^2G,\qquad b=C_r+\frac2r\bigl(z^2+(\ell-1)C\bigr),\qquad \omega=\mathrm db-\frac{\ell\,\mathrm dC}r+2X\,\mathrm dz+r\,\mathrm du,\label{omega}\\
 H=\frac{\ell b}r-\frac{\ell(\ell-1)C}{r^2}+X^2-\frac{\ell z^2}{r^2}+\varepsilon z^2+rz+nu .\notag
\end{gather}
We write $\omega=-w\,\mathrm dr+h\,\mathrm dR$ and $\mathrm d\omega=\lambda\,\mathrm dr\wedge\mathrm dR$, so that $\lambda=h_r+w_R$.
\begin{lemma}\label{noether}
We have $H_r=-\ell w/r$ and $H_R=\ell h/r+\lambda$.
\end{lemma}
\begin{proof}
By \eqref{state} the $r$-derivative of $X^2-\ell z^2/r^2+\varepsilon z^2+rz+nu$ is $-2\ell X^2/r+2\ell z^2/r^3-\ell z$, and $w=-b_r+\ell C_r/r+2X^2+rz$. Hence
\[
 H_r+\frac{\ell w}r=\frac{\ell}{r^2}\Bigl(C_r+\frac{2z^2}r+\frac{2(\ell-1)C}r-b\Bigr)=0 .
\]
For the second identity note that
\[
 \lambda=\frac{\ell C_R}{r^2}+2(X_rz_R+XX_R)+u_R,\qquad h=b_R-\frac{\ell C_R}r+2Xz_R+ru_R .
\]
The terms with $b_R$, $C_R$, $u_R$ and $XX_R$ cancel in $H_R-\ell h/r-\lambda$, and what remains is $2z_R\bigl(\varepsilon z+\frac r2-\frac{\ell X}r-\frac{\ell z}{r^2}-X_r\bigr)=0$.
\end{proof}

\subsection{The assumptions}\label{sec:ass}
We shall use the following properties. They are verified in Section~\ref{sec:zero} for $\varepsilon=0$, in Section~\ref{sec:tension} for $\varepsilon=-1$, and in Section~\ref{sec:comp} for $\varepsilon=1$ and $n\le16$.
\begin{enumerate}
\item[\rm(a)] The map $(r,R)\mapsto(u,z)$ is a diffeomorphism of $\T$ onto $(0,\infty)^2$. The functions $w$ and $h$ are positive on $\T$, and $\omega=\Pi\,\mathrm df$ with smooth positive functions $\Pi$ and $f$ on $\T$. For every $t>0$ the set $\{f=t\}$ is a curve along which $r$ increases from $0$ to $k$, and the values of $q:=w/\Pi$ on this curve fill the interval $(0,\infty)$.
\item[\rm(b)] As a function of $(u,z)$ the function $f$ has a continuous extension to $[0,\infty)^2$ that vanishes only at the origin. We require also that $z\mapsto f(0,z)$ be locally Lipschitz for $z>0$. For $u\to0$ the functions $b/z$ and $G$ tend to zero, uniformly for bounded $z$. Near the points of $(0,\infty)\times\{0\}$ the functions $f$, $b/z$ and $G$ are smooth functions of $u$ and $z^2$.
\item[\rm(c)] Let $\partial_z$ be the derivative at fixed $u$, and put
\[
 \delta=\frac{C_z}z,\qquad e=\omega(\partial_z)=b_z-\frac{\ell C_z}r+2X,\qquad A=1+(\ell-1)G,\qquad
 \mu=\frac{e^2}{2w\bigl(1-\frac{\ell\delta^2}{4A}\bigr)} .
\]
Then $0\le G<1$, $\ell\delta^2<4A$, $e>0$ and $\lambda>0$ on $\T$, and there is a $C^1$ function $\tilde\mu$ on $\T$ with
\begin{equation}\label{ineq}
 \mu\le\tilde\mu<1,\qquad \D\ln(w\tilde\mu)>2\lambda,\qquad \D\ln\frac w{\tilde\mu}>2\tilde\mu\lambda,\qquad\text{where }\D=h\,\partial_r+w\,\partial_R .
\end{equation}
\end{enumerate}
Since $\omega(\D)=0$, the field $\D$ is tangent to the level curves of $f$, and $r$ and $R$ increase in its direction. From $\lambda\,\mathrm dr\wedge\mathrm dR=\mathrm d\Pi\wedge\mathrm df=\mathrm d\ln\Pi\wedge\omega$ we get, by inserting $\D$, and from Lemma~\ref{noether}
\begin{equation}\label{along}
 \D\Pi=\lambda\Pi,\qquad \D H=w\lambda=q\,\D\Pi .
\end{equation}

\begin{lemma}\label{curve}
On a level curve of $f$ let $a=\bigl(1-\frac{\ell\delta^2}{4A}\bigr)/f_z^2$. Then for any two points of the curve and all $s\in\R$
\[
 a\,(s-q)^2+\Pi s-H\ \ge\ \hat\Pi|s|-\hat H ,
\]
where $a$, $q$, $\Pi$, $H$ are taken at the first point and $\hat\Pi$, $\hat H$ at the second one. Equality holds only if $s=q$ and the two points coincide.
\end{lemma}
\begin{proof}
Note that $e=\Pi f_z$, so that $a=\Pi/(2q\mu)\ge\tilde a:=\Pi/(2q\tilde\mu)$. The sum of the last two inequalities in \eqref{ineq} gives $\D\ln w>(1+\tilde\mu)\lambda$, hence $\D\ln q>\tilde\mu\lambda>0$, and $q$ increases strictly along the curve. By \eqref{along} $\D(\Pi s-H)=(s-q)\,\D\Pi$. So for $s>0$ the maximum of $\Pi s-H$ over the curve is attained exactly at the point with $q=s$.

Let $L(s)=\tilde a(s-q)^2+\Pi s-H$, as a function of the first point. By \eqref{along}
\[
 \D L(s)=(s-q)\bigl[(s-q)\,\D\tilde a-2\tilde a\,\D q+\lambda\Pi\bigr],\qquad
 \D\ln\tilde a=2\lambda-\D\ln(w\tilde\mu)<0,\quad \lambda\Pi=2\tilde aq\tilde\mu\lambda<2\tilde a\,\D q .
\]
For $s>q$ the bracket is negative. For $0\le s<q$ it is at most
\[
 q\,|\D\tilde a|-2\tilde a\,\D q+\lambda\Pi=\tilde aq\bigl[\D\ln(w\tilde\mu)-2\lambda-2\D\ln q+2\tilde\mu\lambda\bigr]=-\tilde aq\Bigl[\D\ln\frac w{\tilde\mu}-2\tilde\mu\lambda\Bigr]<0 .
\]
So $L(s)$ decreases along the curve as long as $q<s$ and increases afterwards. For $s>0$ its minimum is attained at $q=s$, where the first term vanishes, and this proves the assertion for $s>0$. For $s=0$ the function $L(0)=\tilde aq^2-H$ increases along the curve, and so does $H$. Hence $L(0)$ is larger than the limit of $-H$ at the beginning of the curve, which is larger than all values $-\hat H$. Finally, for $s<0$ we have $L(s)-L(|s|)=4\tilde a|s|q-2|s|\Pi=2|s|\Pi(1/\tilde\mu-1)>0$.
\end{proof}

\subsection{The pointwise inequality}
\begin{proposition}\label{pointwise}
Suppose that (a)--(c) hold. Let $v$ be a $C^3$ function without zeros on an open subset of $\R^n$. Put
\[
 \hat f=f(|v|,|\nabla v|),\qquad \Theta=\frac bz\,\nabla|v|+G\,\bigl(\Delta|v|\,I-D^2|v|\bigr)\nabla|v| ,
\]
where $b/z$ and $G$ are evaluated at $(|v|,|\nabla v|)$. If $(\hat r,\hat R)\in\T$ is a point with $f(\hat r,\hat R)=\hat f(x)$, then at $x$
\begin{equation}\label{point}
 |D^2v|^2-\varepsilon|\nabla v|^2-n|v|+\dv\Theta\ \ge\ \Pi(\hat r,\hat R)\,|\nabla\hat f|-H(\hat r,\hat R) .
\end{equation}
Let $\nabla v(x)\ne0$, $\eta=\nabla|v|/|\nabla v|$, and let $(r,R)$ be the state with $u=|v(x)|$ and $z=|\nabla v(x)|$. If equality holds in \eqref{point}, then $D^2|v|=X\,\eta\otimes\eta-\frac zr(I-\eta\otimes\eta)$ at $x$.
\end{proposition}
\begin{proof}
We may assume that $v>0$. By (b) both sides depend continuously on the jet of $v$, also where the gradient vanishes, so we may assume that $\nabla v(x)\ne0$. With respect to the splitting $\R\eta\oplus\eta^\perp$ write
\[
 D^2v=\begin{pmatrix}\hat X&\hat Z^{\mathrm T}\\ \hat Z&\hat YI+T\end{pmatrix},\qquad \operatorname{tr}T=0,\qquad
 \xi=\hat X-X,\quad \zeta=\hat Y+\frac zr .
\]
Here $\hat Z\in\R^\ell$, and $T$ is a symmetric matrix of order $\ell$. The rows of $N=\Delta v\,I-D^2v$ are divergence free, $N:D^2v=2\ell\hat X\hat Y+\ell(\ell-1)\hat Y^2-2|\hat Z|^2-|T|^2$ and $N\nabla v=z(\ell\hat Y\eta-\hat Z)$. So the left side of \eqref{point} is
\begin{multline}\label{quadratic}
 \hat X^2+\ell\hat Y^2+2|\hat Z|^2+|T|^2-\varepsilon z^2-nv+\frac bz(\hat X+\ell\hat Y)+z^2\Bigl(\frac bz\Bigr)_{\!v}+z\Bigl(\frac bz\Bigr)_{\!z}\hat X\\
 +G\,N:D^2v+\ell z^2G_v\hat Y+zG_z\bigl(\ell\hat X\hat Y-|\hat Z|^2\bigr) .
\end{multline}
We claim that it is equal to
\begin{equation}\label{normal}
 \Pi q-H+\Pi f_z\,\xi+\xi^2+\ell\delta\,\xi\zeta+\ell A\,\zeta^2+(2-\delta)|\hat Z|^2+(1-G)|T|^2 .
\end{equation}
Both expressions have the same quadratic part, because $\delta=2G+zG_z$. We compare the values and the first derivatives at $\hat X=X$, $\hat Y=-z/r$, $\hat Z=0$, $T=0$. By \eqref{chain} $C_r=-z^3G_v-Xz\delta$. The derivative of \eqref{quadratic} with respect to $\hat Y$ is therefore
\[
 \ell\Bigl(-\frac{2Az}r+\frac bz+z^2G_v+\delta X\Bigr)=\frac\ell z\Bigl(b-C_r-\frac2r\bigl(z^2+(\ell-1)C\bigr)\Bigr)=0 .
\]
The derivative with respect to $\hat X$ is $2X+b_z-\ell C_z/r=e=\Pi f_z$. By \eqref{chain} for $b$ the value of \eqref{quadratic} is
\[
 X^2+\frac{\ell z^2}{r^2}-\varepsilon z^2-nu-b_r-\frac{\ell b}r+\frac{\ell C_r}r+\frac{\ell(\ell-1)C}{r^2} ,
\]
and this is $w-H=\Pi q-H$ by the definitions.

On the other hand $\nabla\hat f=(zf_v+f_z\hat X)\eta+f_z\hat Z$ and $zf_v+f_zX=-f_r=q$, so that $|\nabla\hat f|^2=(q+f_z\xi)^2+f_z^2|\hat Z|^2$. We write $p=|\nabla\hat f|$ and $q+f_z\xi=p\cos\vartheta$, $f_z|\hat Z|=p\sin\vartheta$. Minimizing \eqref{normal} with respect to $\zeta$ and $T$ we see that the left side of \eqref{point} is at least
\[
 a\,(p\cos\vartheta-q)^2+\frac{(2-\delta)\,p^2\sin^2\vartheta}{f_z^2}+\Pi p\cos\vartheta-H .
\]
The coefficient of $\cos^2\vartheta$ is $-p^2/f_z^2$ times
\[
 1-\delta+\frac{\ell\delta^2}{4A}=\Bigl(1-\frac\delta2\Bigr)^2+\frac{\delta^2}4\Bigl(\frac\ell A-1\Bigr)\ge0 ,
\]
since $A\le\ell$ for $G\le1$. So we have a concave function of $\cos\vartheta$. It is at least the smaller one of its values for $\cos\vartheta=\pm1$, and Lemma~\ref{curve} with $s=\pm p$ proves \eqref{point}. If equality holds, then $p=q$ by Lemma~\ref{curve}, and the value for $\cos\vartheta=-1$ is larger than the one for $\cos\vartheta=1$. By concavity $\cos\vartheta=1$, so $\xi=0$ and $\hat Z=0$, and $\zeta=0$ and $T=0$ follow.
\end{proof}

\subsection{The integral inequality}
\begin{proposition}\label{integral}
Suppose that (a)--(c) hold and let $\Omega\subset\R^n$ be an open set of volume $|B_{R_0}|$ with $0<R_0<k$. Then
\[
 \int_\Omega\bigl(|\Delta v|^2-\varepsilon|\nabla v|^2-n|v|\bigr)\ \ge\ -\frac n2\int_{B_{R_0}}u_{R_0}\qquad\text{for all }v\in H^2_0(\Omega).
\]
Equality holds if and only if, after a translation, $\Omega=B_{R_0}\setminus N$ with a relatively closed set $N$ of $H^2$-capacity zero, and $v=u_{R_0}$ or $v=-u_{R_0}$.
\end{proposition}
\begin{proof}
\emph{The value function.} By Lemma~\ref{noether} $\mathrm d(r^\ell H\,\mathrm dr+r^\ell\omega)=r^\ell(\ell h/r+\lambda-H_R)\,\mathrm dr\wedge\mathrm dR=0$. So there is a function $S$ on $\T$ with
\begin{equation}\label{value}
 \mathrm dS=-r^\ell H\,\mathrm dr-r^\ell\omega=-r^\ell H\,\mathrm dr-r^\ell\Pi\,\mathrm df .
\end{equation}
All functions in \eqref{omega} are smooth up to the side $r=R$ of $\T$, and $r^\ell H$ and $r^\ell\omega$ are bounded near the side $r=0$. We normalize $S=0$ for $r=0$. On the side $r=R$ the functions $u$, $z$, $b$ and $C$ vanish. So $\omega$ vanishes in the direction of this side, and $H=\alpha(R)^2$ with $\alpha(R)=u_R''(R)$. Hence, with $c_n=|\partial B_1|$,
\begin{equation}\label{energy}
 c_nS(R,R)=-c_n\int_0^Rs^\ell\alpha(s)^2\dd s=-\frac n2\int_{B_R}u_R .
\end{equation}
For the second equality we differentiate with respect to $R$. The function $\varphi=\partial_Ru_R$ satisfies $\Delta^2\varphi+\varepsilon\Delta\varphi=0$ in $B_R$ and $\varphi=0$, $\partial_\eta\varphi=-\alpha(R)$ on the boundary. Green's formula gives $\frac n2\int_{B_R}\varphi=\int_{B_R}\varphi(\Delta^2+\varepsilon\Delta)u_R=c_nR^\ell\alpha(R)^2$. By \eqref{uR} $\alpha(R)$ is $R^2/(2(n+2))$ for $\varepsilon=0$ and $\frac R2\frac{|\mathrm d a_\varepsilon(R^2/4)/\mathrm dR|}{a_\varepsilon(R^2/4)}$ for $\varepsilon=\pm1$, and it increases strictly from zero.

\emph{The flux through the nodal set.} Let $v\in C_c^\infty(\Omega)$. Almost everywhere on $\{v=0\}$ we have $\nabla v=0$ and $D^2v=0$. Let $s>0$ be a regular value of $|v|$. On the surface $\{|v|=s\}$ the normal component of $\Theta$ is at most $\vartheta(s)|\nabla v|(1+|D^2v|)$, where $\vartheta(s)\to0$ for $s\to0$ by (b), and
\[
 \int_{\{|v|=s\}}|\nabla v|=-\int_{\{|v|>s\}}\Delta|v|\le\int_\Omega|\Delta v| .
\]
So the integral of $\dv\Theta$ over $\{|v|>s\}$ tends to zero for $s\to0$. Let $(\hat r(x),\hat R(x))$ be a measurable choice of points as in Proposition~\ref{pointwise} with $\hat r\le R_0$. Then $H$ is bounded at these points, since $\hat f$ is bounded and $R_0<k$. So the right side of \eqref{point} is bounded from below, and monotone convergence gives
\begin{equation}\label{lower}
 \int_\Omega\bigl(|\Delta v|^2-\varepsilon|\nabla v|^2-n|v|\bigr)\ \ge\ \int_{\{v\ne0\}}\bigl(\Pi(\hat r,\hat R)|\nabla\hat f|-H(\hat r,\hat R)\bigr) .
\end{equation}

\emph{Symmetrization.} By (b) the function $\hat f=f(|v|,|\nabla v|)$ is continuous on $\R^n$ with compact support, and $\{\hat f>0\}$ consists of $\{v\ne0\}$ and of the regular nodal points, where $v=0$ and $\nabla v\ne0$. It is a $C^1$ function outside the nodal set, and \eqref{lower}, applied with a fixed $\hat r$, shows that $|\nabla\hat f|$ is integrable over $\{\hat f>t\}$ for every $t>0$. So $(\hat f-t)^+\in W^{1,1}(\R^n)$ for $t>0$. Let $t_0=\max\hat f$, let $\varrho(t)$ be the radius of the ball of volume $|\{\hat f>t\}|$ for $0<t<t_0$, and $r_0=\varrho(0+)\le R_0$. Let $f^*$ be the nonincreasing function on $(0,r_0)$ with $\{f^*>t\}=(0,\varrho(t))$. It is continuous, $f^*(0+)=t_0$ and $f^*(r_0-)=0$. For $0<r<k$ and $t>0$ let $\Pi(r,t)$, $H(r,t)$ and $S(r,t)$ be the values at the unique point of the curve $\{f=t\}$ with first coordinate $r$. We choose $\hat r=\varrho(\hat f(x))$ if the set $\{\hat f=\hat f(x)\}$ has measure zero. For the remaining, at most countably many values $t$ we have $\nabla\hat f=0$ almost everywhere on $\{\hat f=t\}$, every $\hat r$ between $\varrho(t)$ and $\varrho(t-)$ is admissible, and we integrate $-H(\hat r,t)$ over this set with a function $\hat r$ whose distribution is that of the radius in the shell $\varrho(t)<r<\varrho(t-)$. By the coarea formula and the isoperimetric inequality the right side of \eqref{lower} is at least
\begin{equation}\label{coarea}
 \int_0^{t_0}\Pi(\varrho(t),t)\,c_n\varrho(t)^\ell\dd t-\int_0^{r_0}H(r,f^*(r))\,c_nr^\ell\dd r .
\end{equation}
By \eqref{value} this is the integral of $c_n\,\mathrm dS$ along the monotone curve $r\mapsto(r,f^*(r))$ from $(0,t_0)$ to $(r_0,0)$, that is, $c_nS(r_0,r_0)$. By \eqref{energy} it is not smaller than $-\frac n2\int_{B_{R_0}}u_{R_0}$. This proves the inequality for $v\in C_c^\infty(\Omega)$, and by density for $v\in H^2_0(\Omega)$.

\emph{Equality.} Let equality hold for $v\in H^2_0(\Omega)$. Let $Q[v]\ge0$ be the difference between the left side of \eqref{point} and the supremum of the right side over all points with $f(\hat r,\hat R)=\hat f$. By Lemma~\ref{curve} it is a continuous function of $|v|$, $\nabla|v|$ and $D^2|v|$ where $v\nabla v\ne0$. (For $p=|\nabla\hat f|\to0$ the maximizing point tends to the beginning of the level curve, where $\Pi\to0$.) Take $v_j\in C_c^\infty(\Omega)$ that converge to $v$ in $H^2$ and, together with their derivatives up to the order two, almost everywhere. Let $\hat f_j$ and $\varrho_j$ be the functions that belong to $v_j$. The proof above shows that
\begin{equation}\label{deficits}
 \int_{\{v_j\ne0\}}Q[v_j]\to0,\qquad
 \int_0^\infty\Pi(\varrho_j(t),t)\bigl(\operatorname{Per}\{\hat f_j>t\}-c_n\varrho_j(t)^\ell\bigr)\dd t\to0 .
\end{equation}
By Fatou's lemma $Q[v]=0$ almost everywhere where $v\nabla v\ne0$. Since $|\Omega|<\infty$, the volumes of $\{\hat f_j>t\}$ converge to that of $\{\hat f>t\}$ for all but countably many $t$. By \eqref{deficits}, Fatou's lemma and the lower semicontinuity of the perimeter, for almost every $t$ below $t_0=\operatorname{ess\,sup}\hat f$ the set $\{\hat f>t\}$ is a ball $b_t$ up to a null set.

The function $v$ minimizes the left side in $H^2_0(\Omega)$. So $\Delta^2v+\varepsilon\Delta v$ is a bounded function in $\Omega$, which is equal to $\pm\frac n2$ where $\pm v>0$. Hence $v\in C^2(\Omega)$, $v$ is real analytic on $\{v\ne0\}$, and the open set $\Omega'=\{x\in\Omega:v\nabla v\ne0\}$ has full measure in $\{v\ne0\}$. On $\Omega'$ the Hessian $D^2|v|$ is given by Proposition~\ref{pointwise}. For the functions $r$ and $R$ of $(|v|,|\nabla v|)$ this means $\nabla|\nabla v|=X\eta$ and, by \eqref{state}, $\nabla r=-\eta$ and $\nabla R=0$. Moreover $D\eta=-\frac1r(I-\eta\otimes\eta)$, so $x+r\eta$ is locally constant in $\Omega'$. Hence on every component $\Omega_i$ of $\Omega'$ we have $|v(x)|=u_{R_i}(|x-x_i|)$ with constant $R_i$ and $x_i$, and $\hat f$ is a decreasing function of $|x-x_i|$ there.

Let $t\in\hat f(\Omega_i)$ be such that $\{\hat f>t\}$ is a ball $b_t$ up to a null set. Then $\partial b_t$ contains an open piece of the sphere with centre $x_i$ and the radius $\varrho$ given by $f(\varrho,R_i)=t$, so $b_t$ is the ball with this centre and radius. We justify that these intervals cover almost all of $(0,t_0)$. For $0<b<t_0$ take a line parallel to a coordinate axis meeting both $\{\hat f>b\}$ and $\{\hat f=0\}$ on which the zero extensions of $v,\nabla v$ have locally absolutely continuous representatives and $\hat f=0$ almost everywhere off $\Omega'$. Such lines exist by slicing, Fubini and finite volume. The continuous composition on the line attains every value between $0$ and $b$. The exceptional points off $\Omega'$ with positive value form a null set on the line. Their image is null too. Where $v\ne0$ this follows by local smoothness of the composition law, including at zero slope, and where $v=0$ it follows by applying (b) to $|\nabla v|$. Let $b$ increase to $t_0$.

Thus the centre $x(t)$ of $b_t$ and the number $R(t)$ with $f(\varrho(t),R(t))=t$ are locally constant on an open set of full measure in $(0,t_0)$. By coarea on an exhaustion of $\Omega^\prime$, the volume of $b_t$ is locally absolutely continuous in $t$, because $\nabla\hat f\ne0$ in $\Omega'$. The balls are nested, so $|x(t)-x(s)|\le|\varrho(t)-\varrho(s)|$. Therefore $x(t)$ and $R(t)$ are locally absolutely continuous, and they are constant. We may assume that $x(t)=0$. Letting $t\to0$ we get $|v|=u_{R}$ almost everywhere in $B_{R}$ and $v=0$ almost everywhere outside. By \eqref{energy} the left side of the asserted inequality is $c_nS(R,R)$, and $S(R,R)$ decreases strictly. So $R=R_0$. Since $\Omega$ is open and has the volume of $B_{R_0}$, it is contained in $B_{R_0}$. The function $v/u_{R_0}\in W^{1,1}_{\rm loc}(B_{R_0})$ has only the values $\pm1$, so it is constant. The continuous function $u_{R_0}$ vanishes outside $\Omega$ up to a set of capacity zero, and it is positive in $B_{R_0}$. Hence $B_{R_0}\setminus\Omega$ has capacity zero. Conversely, equality holds in this case, because $H^2_0(B_{R_0}\setminus N)=H^2_0(B_{R_0})$.
\end{proof}

\section{Plates without in-plane stress}\label{sec:zero}
Let $\varepsilon=0$ and choose $G=0$. Then $C=0$, $\delta=0$ and $b=2z^2/r$. By \eqref{uR} $z=r(R^2-r^2)/(4(n+2))$ and $X=(3r^2-R^2)/(4(n+2))$, so
\[
 R^2-r^2=4\sqrt{(n+2)u},\qquad r=z\Bigl(\frac{n+2}u\Bigr)^{1/2},\qquad \frac bz=2\Bigl(\frac u{n+2}\Bigr)^{1/2} .
\]
A short computation gives
\begin{gather*}
 w=\frac{r^2M}{4(n+2)^2},\qquad h=\frac{rR\,((n+3)R^2-(n+1)r^2)}{4(n+2)^2},\qquad \lambda=\frac{R\,((n+3)R^2-(n-1)r^2)}{4(n+2)^2},\\
 e=\frac{r^2}{n+2},\qquad \mu=\frac{2r^2}M,\qquad\text{where }M=(n+2)R^2-nr^2,\\
 \Pi=\frac{r\,((n+3)R^2-nr^2)^{1/2}}{\sqrt3\,(n+2)},\quad
 f=\frac{(R^2-r^2)((n+3)R^2-nr^2)^{1/2}}{4\sqrt3\,(n+2)}=\Bigl(z^2+\frac{4(n+3)}{3\sqrt{n+2}}\,u^{3/2}\Bigr)^{1/2} .
\end{gather*}
In particular $f_r<0<f_R$, and $f$ tends to zero for $R\to r$ and to infinity for $R\to\infty$. On a level curve $q=w/\Pi$ tends to zero for $r\to0$ and to infinity for $r\to\infty$. So (a) and (b) hold. With $\tilde\mu=\mu$ the inequalities \eqref{ineq} follow from
\begin{gather}
 1-\mu=\frac{(n+2)(R^2-r^2)}M,\qquad
 \D\ln(w\mu)-2\lambda=\frac{(n+3)R(R^2-r^2)}{2(n+2)^2},\notag\\
 \D\ln\frac w\mu-2\mu\lambda=\frac{r^2R(R^2-r^2)}{(n+2)^2M} .\label{three}
\end{gather}
Hence Proposition~\ref{integral} holds for $\varepsilon=0$, and it is \eqref{goal} for $\tau=0$, up to the normalization of the load. With the remarks after \eqref{goal} this proves Theorem~\ref{main} for $\tau=0$ in all dimensions. The result is due to Ashbaugh, Bucur, Laugesen and Leylekian \cite{abll} for $n=2$ and to He \cite{he} for $n\ge3$. Their proofs are different: the first one uses Talenti's comparison and an energy on two disks, the second one transfers the planar inequality to plane sections. Here $\Theta=2(n+2)^{-1/2}|v|^{1/2}\nabla|v|$, and in the plane the pointwise inequality estimates $|D^2v|^2-2|v|+\frac23\Delta|v|^{3/2}$ from below by a function of $f=(|\nabla v|^2+\frac{10}3|v|^{3/2})^{1/2}$ and $|\nabla f|$.

\section{Tension}\label{sec:tension}
Let $\varepsilon=-1$, $k=\infty$ and $G=0$. We write $a=a_{-1}$ and use the variables
\[
 x=\frac{r^2}4,\qquad \beta=\frac{R^2}4,\qquad c=\frac{a(x)}{a(\beta)}\in(0,1),\qquad d=1-c .
\]

\subsection{A quotient of Bessel functions}
On $(0,\infty)$ consider the positive functions
\[
 \psi=\frac{xa'}a,\qquad \chi=\frac{x\psi'}\psi,\qquad \kappa=(1-\chi)\,\frac{\nu+\chi+\psi}\psi .
\]
The function $a$ solves $xa''+(\nu+1)a'=a$. Hence
\begin{equation}\label{riccati}
 x=\psi\,(\nu+\chi+\psi),\qquad x\chi'=(1-\chi)(\nu+\chi)-(2\chi-1)\psi .
\end{equation}
At $x=0$ we have $\psi=0$, $\chi=1$ and $\kappa=\frac{\nu+1}{\nu+2}$.
\begin{lemma}\label{bessel}
For $x>0$ we have $\frac12<\chi<1$ and $\frac12<\kappa<\chi$, and $\kappa$ decreases. With $\varpi=2\chi-1$ and $\phi=(2\kappa-1)/\varpi$
\begin{equation}\label{region}
 \frac1\psi>\frac{1-\phi}{1-\varpi},\qquad \frac{1-\phi}{1+\phi}<\frac{2\varpi}{3+\varpi} .
\end{equation}
\end{lemma}
\begin{proof}
For small $x>0$ the power series gives $\chi<1$. By \eqref{riccati} $x\chi'>0$ where $\chi=\frac12$, and $x\chi'<0$ where $\chi=1$. This proves the first assertion. Let $P=\nu+\chi=\frac12(2\nu+1+\varpi)$. Then \eqref{riccati} becomes
\begin{gather}
 x\varpi'=-\frac{P(1-\varpi)(1-\phi)}{1+\phi},\qquad x\phi'=\frac{P(1-\phi)}\varpi-1-\varpi\phi,\label{flow}\\
 x\kappa'=\kappa\Bigl(\frac{P(1-\phi)}{1+\phi}-\varpi\Bigr),\qquad \frac1\psi=\frac{\varpi(1+\phi)}{(1-\varpi)P} .\label{flow2}
\end{gather}
At $x=0$ we have $\varpi=1$ and $\phi=\frac\nu{\nu+2}$. Since $x\phi'<0$ where $\phi=1$, we get $\phi<1$, that is, $\kappa<\chi$.

By \eqref{flow2} $\kappa'<0$ is equivalent to $\phi>\phi_0(\varpi):=\frac{2\nu+1-\varpi}{2\nu+1+3\varpi}$. At $x=0$ both sides are equal. Let $\Delta=\phi-\phi_0(\varpi)$. From \eqref{flow} one finds that where $\Delta=0$
\begin{equation}\label{barrier}
 x\Delta'=\frac{(1-\varpi)(2\nu+1-3\varpi)(2\nu+1+\varpi)}{(2\nu+1+3\varpi)^2}>0 ,
\end{equation}
because $\nu\ge1$. So if $\Delta(x_1)\le0$ for some $x_1>0$, then $\Delta<0$ on $(0,x_1)$. For small $x$ the right side of the equation for $x\Delta'$ decreases in $\phi$ with a derivative close to $-(\nu+2)$, so $x\Delta'\ge|\Delta|$ there, and $|\Delta|$ would increase to infinity for $x\to0$. This is impossible. Hence $\Delta>0$ and $\kappa$ decreases. Since $\phi_0>0$, we have $\kappa>\frac12$. Moreover $P(1-\phi)<\varpi(1+\phi)$. With \eqref{flow2} this gives the first inequality in \eqref{region}, and with $P\ge\frac12(3+\varpi)$ the second one.
\end{proof}

\subsection{The functions of Section~\ref{sec:cal}}
Let $\LL=(-\ln c-d)/d$. For $0<c<1$ we have the elementary bounds
\begin{equation}\label{log}
 \frac{d(2+c)}{1+4c+c^2}\le\LL\le\frac16\Bigl(1+\frac8{1+c}+\frac1c\Bigr)-1\le\frac d{2c} ,
\end{equation}
because Gauss's rule with two nodes underestimates and Simpson's rule overestimates the integral $\int_c^1\mathrm ds/s$.
\begin{lemma}\label{tensionstates}
There is a number $\bar\kappa\in[\frac12,\kappa(x)]$, depending on $(r,R)$, such that with $m=\frac c2+\bar\kappa\LL$ and
\[
 T=d\Bigl(m+\frac x\psi\Bigr)+c^2\psi,\qquad \Lambda=d\Bigl(m+\frac x\psi+c\psi\Bigr)+2c^2\chi\psi,\qquad \gamma=\sqrt\beta\,\frac{a'(\beta)}{a(\beta)}
\]
we have
\[
 w=2(xd+c^2\psi^2),\qquad h=2\sqrt x\,\gamma\,T,\qquad \lambda=\gamma\Lambda,\qquad 0<e<2c\psi ,
\]
and $\D F=2\gamma\,(xTF_x+c\psi dm\,F_c)$ for functions $F$ of $x$ and $c$. Here $\psi$, $\chi$ and $\kappa$ are taken at $x$.
\end{lemma}
\begin{proof}
By \eqref{uR} $z=\sqrt x\,d$. With $xc_x=c\psi$ and $c_\beta=-ca'(\beta)/a(\beta)$ we get $X=c\psi-\frac d2$, $b=\sqrt x\,d^2$ and $u=\beta-x-M$ with $M=a(\beta)^{-1}\int_x^\beta a$. Inserting this into \eqref{omega} we obtain $w=2(xd+c^2\psi^2)$ and $h=2\sqrt x\,\gamma(\frac{cd}2+c^2\psi+M)$, and
\[
 \lambda=h_r+w_R=\gamma\Bigl(\frac{cd}2+M+cd\psi+2c^2\chi\psi\Bigr) ,
\]
where $xM_x=-xc$ is used. In the integral for $M$ we substitute $s=\ln(a(t)/a(x))$. The function $t/\psi(t)$ has the derivative $\kappa(t)$ with respect to $s$, because of \eqref{riccati}. By Lemma~\ref{bessel} $\frac12<\kappa(t)\le\kappa(x)$ for $t\ge x$. Therefore
\[
 M=c\int_0^{-\ln c}\frac t{\psi(t)}\,e^s\dd s=\frac{xd}\psi+\bar\kappa\,d\LL\qquad\text{with some }\bar\kappa\in\bigl[\tfrac12,\kappa(x)\bigr] .
\]
This gives the formulas for $h$ and $\lambda$. The formula for $\D$ follows with $\frac{cd}2+M=d(m+\frac x\psi)$. Finally, the derivative at fixed $u$ is taken in the direction of $u_\beta\partial_x-u_x\partial_\beta$, and one obtains
\[
 e=2c\psi\,\frac{E_0}{E_0+\psi d^2\bar\kappa\LL/x},\qquad E_0=d^2-\frac{2c\psi^2}x\,\bar\kappa d\LL .
\]
Here $E_0>0$, because $\psi^2<x$ by \eqref{riccati}, $\bar\kappa<1$ and $2c\LL\le d$ by \eqref{log}.
\end{proof}
In particular $w$, $h$ and $\lambda$ are positive, and
\[
 \mu=\frac{e^2}{2w}<\frac{c^2\psi^2}{xd+c^2\psi^2} .
\]
For large $R$ the last inequality in \eqref{ineq} fails for $\tilde\mu=\mu$, since $\mu$ is exponentially small away from the boundary. We choose
\begin{equation}\label{mutilde}
 \tilde\mu=\frac{c^2\psi^2+\sigma xd}{c^2\psi^2+xd},\qquad \sigma=\frac{d\,(1+5c)}{16} .
\end{equation}
Then $\mu<\tilde\mu<1$, since $0<\sigma<\frac18$. The polynomial $\sigma$ was found by trial; there is some freedom.

\begin{lemma}\label{tensioninequalities}
We have $\D\ln(w\tilde\mu)>2\lambda$ and $\D\ln(w/\tilde\mu)>2\tilde\mu\lambda$.
\end{lemma}
\begin{proof}
Let $W_0=xd+c^2\psi^2$, $N_0=c^2\psi^2+\sigma xd$ and $\D_1F=xTF_x+c\psi dm\,F_c$. We have to show that
\begin{equation}\label{two}
 \D_1N_0-\Lambda N_0>0,\qquad 2N_0\,\D_1W_0-W_0\,\D_1N_0-\Lambda N_0^2>0 .
\end{equation}
Let $\Gamma=(\nu+\chi+\psi)/\psi=(1+\varpi\phi)/(1-\varpi)$, $s=(1+5c)/16$, $s'=\frac5{16}$ and $l=2\bar\kappa\LL$, so that $\sigma=ds$ and $m=\frac12(c+l)$. All derivatives in \eqref{two} can be expressed by \eqref{riccati}, and one finds that the left sides are $cd\psi^2(\psi A_3+A_2)$ and $d\psi^4(\psi B_3+B_2)$ with
\begin{align*}
 A_3&=\Gamma\bigl(md\,(s'd-2s)+c-\sigma\bigr)-2c\kappa(1-\sigma)+cl,\qquad A_2=mc\varpi,\\
 B_3&=d^3s(1-\sigma)\Gamma^3+cd^2\Gamma^2\bigl(2cs-ds^2(1+c)-\tfrac12(c+l)ds'\bigr)\\
 &\quad{}+c^2\Gamma\bigl(d\,(2\kappa(1-\sigma)^2-c)-l+\sigma l(c+2d)-\tfrac12c(c+l)d^2s'\bigr)+c^4l,\\
 B_2&=m\bigl(c^4\varpi+2c^2d\kappa(1-2\sigma)+c^2d\sigma\Gamma+\sigma(1-\sigma)d^2\Gamma^2\bigr) .
\end{align*}
The dimension has disappeared. Since $A_2>0$ and $B_2>0$, it suffices by \eqref{region} to show that $A_3+\pi_0A_2$ and $B_3+\pi_0B_2$ are positive with $\pi_0=(1-\phi)/(1-\varpi)$.

These expressions are functions of $c,\varpi,\phi$ and of $\bar\kappa$, $\LL$. They are affine in $l$, and so in each of the variables $\bar\kappa$ and $\LL$. So we may replace $\bar\kappa$ by $\frac12$ or $\kappa=\frac12(1+\varpi\phi)$, and $\LL$ by the lower or the upper bound in \eqref{log}. This leaves eight functions of $(c,\varpi,\phi)$. By \eqref{region} we can write
\[
 c=1-d,\qquad \frac{1-\phi}{1+\phi}=\frac{2\varpi g}{3+\varpi},\qquad (d,\varpi,g)\in(0,1)^3 .
\]
After multiplication by positive factors, which are powers of $1-\varpi$ and $3+\varpi+2\varpi g$ and the denominators of \eqref{log}, the eight functions become polynomials in $(d,\varpi,g)$ with rational coefficients, of degrees at most $(9,8,4)$. The script \texttt{tension.py} computes their coefficients with respect to the Bernstein basis of the cube $[0,1]^3$ in exact rational arithmetic. For the second inequality in \eqref{two} all coefficients are nonnegative. For the first inequality this is true for one of the four polynomials, and for the other three after a bisection of the cube in the direction of $d$. No polynomial vanishes identically. So all of them are positive in the open cube, also on the bisecting plane, where at least one coefficient of the restricted polynomial is positive. The script also verifies the formulas for $A_3,\dots,B_2$ and \eqref{flow}--\eqref{barrier} with $\nu$ as a symbol.
\end{proof}

\subsection{The comparison function}
\begin{lemma}\label{tensionlevel}
The properties (a) and (b) hold for $\varepsilon=-1$.
\end{lemma}
\begin{proof}
\emph{The map $(r,R)\mapsto(u,z)$.} At fixed $r$ we have $u_\beta=\frac{a'(\beta)}{a(\beta)}M>0$, and $u=\beta-x-M$ increases from zero to infinity, because $M=\psi(\beta)+\nu-c(\psi(x)+\nu)\le\sqrt\beta+\nu$. So for every $v>0$ the set $\{u=v\}$ is a curve $R=R(r)$, $0<r<\infty$. With the notation of the last proof, along this curve
\[
 \frac{\mathrm dz}{\mathrm dr}=\frac d2-c\psi+\frac{cxd}M=\frac d2-\frac{c\psi\bar\kappa d\LL}M\ge\frac{E_0}{2d}>0 .
\]
For $r\to0$ the radius $R$ has a finite limit, and $z\to0$. Since $z/r=\frac d2$ decreases in $r$ on each ball, $v\le z(R^2-r^2)/(2r)=2z(\beta-x)/r$. Suppose that $z$ stays bounded for $r\to\infty$. Then $d=2z/r\to0$, and $-\ln c=\int_x^\beta\frac{\psi(t)}t\dd t\ge(\beta-x)\frac{\psi(\beta)}\beta$, because $\chi<1$. As $\psi(\beta)/\sqrt\beta\to1$, it follows that $\beta-x$ is bounded, and then $v\le2z(\beta-x)/r\to0$, a contradiction. So $z\to\infty$.

\emph{The orbits.} The curves $\{f={\rm const}\}$ have to be the orbits of $\D$. In the coordinates $(x,\beta)$ the field $\D$ is a positive multiple of
\[
 \D_0=T\,\partial_x+\frac{\beta}{\psi(\beta)}\Bigl(d+\frac{c^2\psi^2}x\Bigr)\partial_\beta ,
\]
which is smooth in $0\le x\le\beta<\infty$. On the side $x=\beta$ both components are equal to $\psi$, so this side is invariant. On the side $x=0$ the first component is $T>0$ for $\beta>0$. The field vanishes only at the origin. There its linear part has the eigenvalues $\frac1{\nu+1}$ and $-\frac1{2(\nu+1)}$, and the unstable manifold is the side $x=\beta$. So no orbit in $\T$ starts at the origin, and each orbit in $\T$ starts at a point of the side $x=0$. Since $\mathrm d\beta/\mathrm dx$ is bounded on orbits for bounded $x$, we have $x\to\infty$ along every orbit. Let $f$ be the value of $u$ at the starting point. This is a smooth function on $\T$ and on the side $x=0$, $\beta>0$, without critical points, and it takes all positive values. As $\omega(\D)=0$, we have $\omega=\Pi\,\mathrm df$, and $\Pi/r$ is positive up to the side $x=0$, because $\omega(\partial_\beta)=rT\,a'(\beta)/a(\beta)$. So $q=w/\Pi\to0$ for $r\to0$.

\emph{Behaviour at infinity.} By Lemma~\ref{tensionstates} the derivatives along an orbit are
\begin{equation}\label{zx}
 \frac{\mathrm d\ln d}{\mathrm d\ln x}=-\frac{c\psi m}T,\qquad
 \frac{\mathrm d\ln z}{\mathrm d\ln x}=\frac12-\frac{c\psi m}T=\frac{d(m+x/\psi)-2c\psi\bar\kappa\LL}{2T} .
\end{equation}
Since $2c\LL\le d$ and $\psi<x/\psi$, $z$ increases. Consider orbits that start in a compact set of the side $x=0$, $\beta>0$. For $x\ge1$ the quotients $m$, $\frac1m$, $\frac x{\psi^2}$ and $\frac T\psi$ are bounded, uniformly for these orbits. So $d$ is bounded by a constant times a negative power of $x$, by the first equation in \eqref{zx}, and $\mathrm d\ln z/\mathrm d\ln x=O(d)$. Hence $z$ has a finite limit $z_\infty$. By \eqref{along} and Lemma~\ref{tensionstates} $\D_1\ln\Pi=\frac12\Lambda$ and $\D_1\ln\psi=\chi T$, so
\[
 \frac{\mathrm d}{\mathrm d\ln x}\ln\frac\Pi\psi=\frac dT\Bigl(\bigl(\tfrac12-\chi\bigr)\Bigl(m+\frac x\psi\Bigr)+\frac{c\psi}2\Bigr)=O(d) .
\]
Therefore $\Pi/\psi$ has a positive limit $\Pi_\infty$, and $q=w/\Pi\sim2\psi/\Pi_\infty\to\infty$. This completes the proof of (a). At fixed $r$ the definitions give $\Pi\,\mathrm df=\omega=\frac{2T}c\,\mathrm dz$. As $T/(c\psi)\to1$, the derivative of $z$ with respect to $f$ on the lines $x={\rm const}$ converges to $\frac12\Pi_\infty$, locally uniformly. So $z_\infty$ is a $C^1$ function of $f$ with positive derivative. It is unbounded, because $z_\infty>z$ on the orbit. It tends to zero for $f\to0$, because then the orbits pass the line $x=1$ at points where $d$ is small, and \eqref{zx} shows $z_\infty\le Cz$ there.

\emph{Boundary values.} Let $(x_j,\beta_j)\in\T$ with $u\to0$ and $z\to z_0\ge0$. If $x_j$ is bounded, then $\beta_j-x_j\to0$, so $d\to0$, $z_0=0$ and, by the continuous dependence of the orbits on their starting points, $f\to0$. If $x_j\to\infty$, then $d=z/\sqrt{x_j}\to0$, and integration of \eqref{zx} gives $z<z_\infty\le z\,(1+O(d))$, so $z_\infty\to z_0$. Hence the inverse function of $f\mapsto z_\infty$ is the continuous extension of $f$ to the side $u=0$. We have also seen that $b/z=d\to0$. For $z=0<u$ we are on the side $x=0$. There $(x,\beta)\mapsto(u,z^2)$ has the Jacobian determinant $-d^2u_\beta\ne0$, so smooth functions of $(x,\beta)$ are smooth functions of $(u,z^2)$. This proves (b).
\end{proof}
By Lemmas~\ref{tensionstates}, \ref{tensioninequalities} and~\ref{tensionlevel} Proposition~\ref{integral} holds for $\varepsilon=-1$.

\subsection{Proof of Theorem~\ref{main} for \texorpdfstring{$\tau>0$}{tau>0}}\label{sec:scaling}
For $v\in H^2_0(\Omega)$ let $v(x)=\frac2n\tau^{-2}\tilde v(\sqrt\tau x)$. Then
\begin{equation}\label{scale}
 \int_\Omega\bigl(|\Delta v|^2+\tau|\nabla v|^2-2|v|\bigr)=\frac4{n^2}\,\tau^{-2-\frac n2}\int_{\sqrt\tau\,\Omega}\bigl(|\Delta\tilde v|^2+|\nabla\tilde v|^2-n|\tilde v|\bigr) .
\end{equation}
So Proposition~\ref{integral} gives \eqref{goal}, where the right side is the value for the ball, and the cases of equality. As explained after \eqref{goal}, this proves the bounds for the compliance and for $\int|u_\rho|$. If one of them is an equality, then $u_\rho$ gives equality in \eqref{goal}. So $\Omega$ is a ball up to a set of capacity zero, $u_\rho=\pm U$, and $\rho u_\rho=|u_\rho|$ shows that $\rho$ is the sign of $u_\rho$. Conversely, $\rho=\pm1$ gives equality on such a set.\qed

\section{Compression}\label{sec:comp}
Let $\varepsilon=1$ and $k=j_{n/2,1}$. We write $a=a_1$. The function $a$ solves $xa''+(\nu+1)a'+a=0$, so $(x^{\nu+1}a')'=-x^\nu a$ and $a$ decreases from one to its first zero $\beta_k=k^2/4$. In the same way $-a'$ is positive and decreases on $[0,\beta_k]$. We choose
\begin{equation}\label{G}
 G=\frac{\theta\,(4+\theta+\theta^2)}{6\,(n+2)},\qquad \theta=1-\frac{a'(R^2/4)}{a'(r^2/4)}\in[0,1) .
\end{equation}
In particular $0\le G<\frac1{n+2}$. If $G=0$, the inequality $\mu<1$ fails for $R$ close to $k$.

This choice is not canonical, but it is not arbitrary either. By (b) the function $b/z$ has to vanish at the nodal points of a deflection. If $g=G/(\frac{R^2}4-\frac{r^2}4)$, this means $3\beta_kg=1$ for $r=R=k$, as we shall see in Lemma~\ref{level}. The same condition appears in \cite{dsz2}. A second restriction comes from the last inequality in \eqref{ineq} with $\tilde\mu=\mu$ near the side $r=R$ of $\T$. Put $\beta=\frac{R^2}4$, $\varrho=-a(\beta)/a'(\beta)$ and $g_0=1-3\beta g|_{r=R}$. A calculation shows that the inequality holds to first order at this side if and only if
\[
 \frac{\beta^2}{\beta-\nu\varrho+\varrho^2}\,\frac{\mathrm d}{\mathrm d\beta}\frac{g_0}{\sqrt\beta}\quad\text{is strictly decreasing in }\beta .
\]
For $g_0=\frac{\varrho}{\nu+1}$ this function is $-\frac{\sqrt\beta}{\nu+1}\bigl(1-\frac{\varrho}{2(\beta-\nu\varrho+\varrho^2)}\bigr)$, and it decreases in every dimension. This means $g|_{r=R}=-\frac{2a''(\beta)}{3(n+2)a'(\beta)}$, and \eqref{G} has this property. The coefficients of $\theta^2$ and $\theta^3$ were found numerically. The formula serves all dimensions $n\le16$ with some room to spare in \eqref{ineq}. For $n=18$ the inequality $\mu<1$ fails near $r=0.8\,k$, $R=k$.

\subsection{Regular coordinates}
Let
\[
 \alpha=\frac{r^2}4,\quad\beta=\frac{R^2}4,\quad y=\beta-\alpha,\qquad
 \bar a(x)=\nu\sum_{i\ge0}\frac{(-x)^i}{i!\,\nu(\nu+1)\cdots(\nu+i-1)} .
\]
Then $\bar a'=-a$. We write $a=a(\alpha)$, $a'=a'(\alpha)$, $E=a(\beta)$, $E'=a'(\beta)$. By \eqref{uR}
\begin{equation}\label{uzX}
 u=\frac{\bar a(\alpha)-\bar a(\beta)}E-y,\qquad z=\frac r2\,\frac{a-E}E,\qquad X=-\frac{a-E+2\alpha a'}{2E} .
\end{equation}
The divided differences
\[
 \pi=\frac{a-E}y,\quad \eta=\frac{\bar a(\alpha)-\bar a(\beta)}y,\quad \hat\pi=\frac{\pi+a'}y,\quad \hat\eta=\frac{\eta-a}y,\quad \zeta=\frac{E'-a'}y
\]
are entire functions of $(\alpha,\beta)$. We have $\theta=-y\zeta/a'$ and $G=yg$ with $g=-\zeta(4+\theta+\theta^2)/(6(n+2)a')$. This is an analytic function near the triangle $0\le\alpha\le\beta\le\beta_k$. Put $\gamma=\pi^2g$. Subscripts $\alpha,\beta$ denote partial derivatives with respect to these variables. Consider the following functions:
\begin{align*}
 W&=\alpha a'^2+yW_1, &W_1&=E\pi-3\alpha\gamma+3y(\alpha\gamma)_\alpha-\tfrac12y^2(\alpha\gamma)_{\alpha\alpha}+\tfrac{\ell-1}4y(3\gamma-y\gamma_\alpha),\\
 V&=\alpha E'aa'+yV_1, &V_1&=-E'(\tfrac12\pi a+E\eta)-\alpha q_1+y\bigl(\tfrac\ell4q_1+\tfrac12\alpha(q_1)_\alpha\bigr),\\
 Z&=\alpha E'a'j_1+\pi V_1+E'\eta W_1, &q_1&=E(3\gamma+y\gamma_\beta)-2yE'\gamma,\\
 J&=\alpha j_1+\tfrac12\eta\pi, &j_1&=a\hat\pi+a'\hat\eta,\\
 A&=1+(\ell-1)yg, &l_1&=a'\hat\eta+\zeta\eta+a'\pi+E\hat\pi,\\
 Q&=4AE'^2J^2-\ell y^2N^2, &N&=\rlap{$-3\alpha\pi gl_1+E'\eta\bigl((\alpha\pi g)_\alpha+\alpha\pi_\alpha g\bigr)-\alpha(E\gamma_\beta-2E'\gamma),$}\\
 L&=\rlap{$V+2\alpha(V_\alpha+EW_\beta-2E'W)$}
\end{align*}
and, with the vector field $\D_0=V\partial_\alpha+EW\partial_\beta$,
\begin{align*}
 P_1&=WQ-4\alpha AZ^2,\\
 P_2&=A\bigl[ZQ\bigl(V+2\alpha(E'W-V_\alpha-EW_\beta)\bigr)+2\alpha Q\,\D_0Z-\alpha Z\,\D_0Q\bigr]+\alpha ZQ\,\D_0A,\\
 P_3&=A\bigl[2ZQ\,\D_0W-2WQ\,\D_0Z+WZ\,\D_0Q-2E'W^2ZQ-4AZ^3L\bigr]-WZQ\,\D_0A .
\end{align*}
\begin{lemma}\label{formulas}
On $\T$ we have $\omega=rE^{-3}(-EW\,\mathrm d\alpha+V\,\mathrm d\beta)$ and
\begin{gather*}
 w=\frac{2\alpha W}{E^2},\quad h=\frac{2\sqrt{\alpha\beta}\,V}{E^3},\quad \lambda=\frac{\sqrt\beta\,L}{E^3},\quad
 e=-\frac{2\alpha Z}{EE'J},\quad \delta=\frac{yN}{E'J},\quad \mu=\frac{4\alpha AZ^2}{WQ},\\
 1-\mu=\frac{P_1}{WQ},\qquad \D\ln(w\mu)-2\lambda=\frac{2\sqrt\beta\,P_2}{E^3AZQ},\qquad \D\ln\frac w\mu-2\mu\lambda=\frac{2\alpha\sqrt\beta\,P_3}{E^3AWZQ} .
\end{gather*}
\end{lemma}
\begin{proof}
With $\hat z=2z/r=y\pi/E$ we have $C=\alpha\hat z^2yg$, $b=\frac r2(C_\alpha+\hat z^2+(\ell-1)C/\alpha)$ and
\begin{multline*}
 \omega=r\Bigl[-\bigl(\hat z+\alpha\hat z_\alpha^2-\tfrac12C_{\alpha\alpha}-\tfrac{\ell-1}4(C/\alpha)_\alpha\bigr)\mathrm d\alpha\\
 +\bigl(\tfrac12C_{\alpha\beta}+\tfrac{\ell-2}4(C/\alpha)_\beta+\tfrac12\hat z\hat z_\beta-\alpha\hat z_\alpha\hat z_\beta+u_\beta\bigr)\mathrm d\beta\Bigr].
\end{multline*}
We insert \eqref{uzX} and use $u_\beta=-E'y\eta/E^2$. This gives the formula for $\omega$, and those for $w$, $h$ and $\lambda$ follow. In particular $\D=2\alpha\sqrt\beta\,E^{-3}\D_0$. At fixed $u$ one differentiates in the direction of $u_\beta\partial_\alpha+\hat z\partial_\beta$. The powers of $y$ cancel because $a\pi+a'\eta=yj_1$ and $E'\eta+E\pi=yl_1$, and we obtain $e$ and $\delta$. Hence $1-\frac{\ell\delta^2}{4A}=Q/(4AE'^2J^2)$, which gives $\mu$. The last three formulas follow by differentiation, where $\D_0E=EE'W$ is used. The script \texttt{exact\_formulas.py} checks all formulas of the lemma against the definitions of Section~\ref{sec:cal} in exact rational arithmetic.
\end{proof}

\subsection{The inequalities}
\begin{lemma}\label{certificate}
Let $2\le n\le16$. The functions $W,V,Z,J,Q,L$ and $P_1,P_2,P_3$ are positive for $0\le\alpha<\beta<\beta_k$. The function $V$ is also positive for $0\le\alpha<\beta=\beta_k$.
\end{lemma}
\begin{proof}
The proof is a computation with rigorous error bounds for each of the fifteen dimensions. For reproducibility we give details of the truncations. The number $\beta_k$ is located by a scan of mesh $1/16$ and bisection. On $[0,50]$ the tail after term $129$ of $a$ is below $10^{-60}$ by the ratio test, and it is included in all signs that are used. Successive positive zeros in the radial variable are at least $\pi$ apart by Sturm comparison applied to $\sqrt r J_\nu(r)$, so the scan cannot skip a root. For the two series $a$ and $\nu a+xa'$ the omitted coefficients are bounded in the sum of absolute values weighted by $i^3(\beta_k+R_*)^i$ by $10^{-40}$, where $i$ denotes the index and $R_*$ is the initial expansion radius in the program. Indeed $\beta_k+R_*<50$, and from $i=125$ the ratio is below $1/2$. The factor $i^3$ covers the monomials in the divided differences. The variables are $y$ and $\beta$ with $0\le y\le\beta\le\beta_k$.

(i) The functions $P_1,P_2,P_3$ vanish for $y=0$. For example, for $y=0$ we have $W=\alpha a'^2$, $Z=a'^2J$, $A=1$ and $Q=4a'^2J^2$, so $P_1=0$. At the corner $y=0$, $\beta=\beta_k$ the functions $P_1/y$ and $P_2/y$ and all first derivatives of $P_3/y$ vanish, and so does $P_3/y$. To prove this we expand all functions in powers of $y$. The coefficients are polynomials in $\nu$, $\beta$, $\beta^{-1}$, $E$, $E'$ and in the coefficients of $g$. The coefficients of $y^0$ vanish identically, for every $\nu$ and every function $g$. For the others we use only $E=0$ and $3\beta_kg=1$ at the corner; the second relation follows from \eqref{G} and the differential equation of $a$. The script \texttt{exact\_zeros.py} carries out this computation in exact arithmetic.

(ii) The positivity is shown by the script \texttt{certificate.py}, which uses the ball arithmetic of the library Arb \cite{arb}. The region is covered by rectangles in the variables $(y,\beta)$, between $132$ for $n=2$ and $872$ for $n=16$. On each rectangle the functions are expanded in a Taylor series at one point. The basic functions are expanded up to the order $22$, and for sums, products, quotients and derivatives the script computes all coefficients up to the order $18$ and a bound for the weighted sum of the moduli of the remaining ones. The Taylor polynomials are bounded from below by their Bernstein coefficients on the rectangle. On rectangles that touch the side $y=0$ this is done for $P_i/y$. At the corner $y=0$, $\beta=\beta_k$ and at the origin, where $W$, $V$ and $L$ vanish, a function with a zero of order $j$ is written as a homogeneous polynomial of degree $j$ in the two distances, with coefficients that are shown to be positive.
\end{proof}
Two further programs serve as a check. The script \texttt{box\_certificate.py} proves the lemma for $n=2$ and $n=3$ in a different way, with enclosures of the Taylor coefficients on smaller boxes and without bounds for sums of moduli. The script \texttt{formula\_check.py} compares the formulas of Lemmas~\ref{tensionstates} and~\ref{formulas} with finite differences, in high-precision floating point arithmetic.

By Lemma~\ref{formulas} and Lemma~\ref{certificate} the functions $w$ and $h$ are positive and assumption (c) holds with $\tilde\mu=\mu$; note that $E>0$ and $E'<0$ in $\T$.

\subsection{The comparison function}
\begin{lemma}\label{level}
Let $2\le n\le16$. The properties (a) and (b) hold for $\varepsilon=1$.
\end{lemma}
\begin{proof}
\emph{The map $(r,R)\mapsto(u,z)$.} Let $B=\int_\alpha^\beta a$. At fixed $r$ we have $u_\beta=-E'B/E^2>0$, and $u$ increases from zero to infinity for $r<R<k$. So for every $v>0$ the set $\{u=v\}$ is a curve $R=R(r)$, $0<r<k$. Along this curve
\[
 \frac{\mathrm dz}{\mathrm dr}=\frac{a-E}{2E}+\frac{\alpha a}E\Bigl(\frac{a-E}B+\frac{a'}a\Bigr)>0 ,
\]
since $(a-E)/B$ is the mean value of $-a'/a$ over $[\alpha,\beta]$ with respect to the weight $a$, and $-a'/a$ increases by the partial fraction expansion of $J_{\nu+1}/J_\nu$. For $r\to0$ the radius $R$ has a limit smaller than $k$, and $z\to0$. For $r\to k$ we use that $z/r$ decreases in $r$ on each ball, so that $v\le z(R^2-r^2)/(2r)$ and $z\to\infty$.

\emph{The field $\D_0$.} The curves $\{f=\mathrm{const}\}$ have to be the orbits of the analytic field $\D_0=V\partial_\alpha+EW\partial_\beta$, which we consider on the closed triangle $0\le\alpha\le\beta\le\beta_k$. For $\alpha=\beta$ we have $V=EW=\alpha aa'^2$, and for $\beta=\beta_k$ we have $E=0$. So these two sides are invariant. On the side $\alpha=0$ we have $V>0$. The field vanishes only at $(0,0)$ and at $(\beta_k,\beta_k)$, and $V$ and $EW$ are positive in $\T$. Hence $\alpha$ and $\beta$ increase along the orbits in $\T$, and all these orbits tend to the corner $(\beta_k,\beta_k)$.

At the origin
\[
 \D_0\alpha=\frac{\alpha}{(\nu+1)^2}+\frac{(2\nu+3)\,y}{2(\nu+1)^2}+\dots,\qquad \D_0y=-\frac y{2(\nu+1)^2}+\dots ,
\]
where the dots stand for terms of higher order. So the origin is a saddle point whose unstable manifold is the side $y=0$. No orbit in $\T$ starts at the origin, and each orbit starts on the side $\alpha=0$.

Near the corner we use the coordinates $y$ and $E$. Put $\theta_k=\beta_k|a'(\beta_k)|^3$. The linear part of $\D_0$ at the corner is $-\theta_k(y\partial_y+E\partial_E)$, and the curves $y=0$ and $E=0$ are invariant. So
\[
 \D_0\ln y=-\theta_k+\kappa_1,\qquad \D_0\ln E=-\theta_k+\kappa_2
\]
with analytic functions $\kappa_1,\kappa_2$ that vanish at the corner. Let $\varphi_t$ be the flow of $\D_0$. Near the corner $\varphi_t$ and its derivatives with respect to the initial point are $O(e^{-\theta_kt/2})$ in these coordinates. Hence $K=\int_0^\infty(\kappa_1-\kappa_2)\circ\varphi_t\dd t$ is a smooth function near the corner that vanishes at the corner, and $e^Ky/E$ is constant along the orbits. On the orbits in $\T$ it takes all positive values.

\emph{Definition of $f$.} Near the corner let $f=\frac k2|a'(\beta_k)|\,e^Ky/E$. We extend $f$ to $\T$ and to the side $\alpha=0$ as a constant along the orbits. This is a smooth function without critical points. Since $z=\frac r2y\pi/E$ and $\pi=-a'(\beta_k)$ at the corner,
\begin{equation}\label{limit}
 \frac fz\to1\quad\text{if }(\alpha,\beta)\to(\beta_k,\beta_k)\text{ in }\T .
\end{equation}
As $\omega(\D_0)=0$, we have $\omega=\Pi\,\mathrm df$. Near the corner $\omega$ and $\mathrm df$ are positive on $\partial_y$, so $\Pi>0$ there and hence in $\T$. The function $f$ is increasing in $\beta$ on the side $\alpha=0$, since $\omega(\partial_\beta)/r=V/E^3>0$, and it takes all positive values there. We have $q=w/\Pi\to0$ for $\alpha\to0$, because $\omega/r$ does not vanish on this side. At the corner the definition of $f$ gives $\partial_yf\sim z/y$ at fixed $\beta$, and with $\omega(\partial_y)=rW/E^2$ we get $q\sim\beta_k|a'(\beta_k)|/E\to\infty$. This proves (a).

\emph{Boundary values.} Let $(\alpha_j,\beta_j)$ be points of $\T$ with $u\to0$ and $z\to z_0\ge0$. Then $y_j\to0$, because $u$ is bounded from below by a positive constant where $y$ is, also for $\beta\to\beta_k$. If the points tend to the corner, then $f\to z_0$ by \eqref{limit}. Otherwise we may assume that $\beta_j\to\beta_\infty<\beta_k$. Then $z\to0$. The orbits through these points start at points $(0,\beta_j^0)$ with $\beta_j^0\to0$, because the orbits starting at $(0,\beta^0)$ with $\beta^0\ge s>0$ keep a positive distance from the side $y=0$ for $\beta\le\frac12(\beta_\infty+\beta_k)$. So $f\to0$. Hence $f(0,z)=z$ defines the continuous extension of $f$ to $u=0$. For $z=0<u$ we are on the side $\alpha=0$, where $f>0$. There $(\alpha,\beta)\mapsto(u,z^2)$ has the nonzero Jacobian determinant $-\hat z^2u_\beta$, so smooth functions of $(\alpha,\beta)$ are smooth functions of $(u,z^2)$.

Finally $G=yg\to0$ for $u\to0$ and bounded $z$. The formula for $b$ in the proof of Lemma~\ref{formulas} shows that $b/z$ is $\hat z$ times the analytic function $1+\ell yg-\alpha g+y\alpha g_\alpha+2\alpha a'g/\pi$, whose value at the corner is $1-3\beta_kg=0$. The function $\hat z=2z/r=y\pi/E$ is bounded near the corner if $z$ is bounded, and it tends to zero if $y\to0$ and $\beta$ stays away from $\beta_k$. Hence $b/z\to0$. This proves (b).
\end{proof}

\subsection{Proof of Theorem~\ref{main} for \texorpdfstring{$\tau<0$}{tau<0}, and of Corollary~\ref{buckling}}
Let $2\le n\le16$ and $\tau=-\sigma$ with $0<\sigma<\Lambda_m$. By a dilation as in Section~\ref{sec:scaling}
\[
 \int_\Omega\bigl(|\Delta v|^2-\sigma|\nabla v|^2-2|v|\bigr)=\frac4{n^2}\,\sigma^{-2-\frac n2}\int_{\sqrt\sigma\,\Omega}\bigl(|\Delta\tilde v|^2-|\nabla\tilde v|^2-n|\tilde v|\bigr),
\]
and $\sqrt\sigma\,\Omega$ has the volume of $B_{R_0}$ with $R_0=\sqrt\sigma R_m<j_{n/2,1}$. So Proposition~\ref{integral} gives \eqref{goal} for all these $\tau$. In particular $E_\tau$ is coercive, and the theorem follows as for $\tau>0$. The corollary follows from $E_\tau\ge0$ for $\tau\to-\Lambda_m$.\qed

\section{A quantitative inequality in the plane}\label{sec:stability}
In this section $n=2$, $B=B_1$ and $\mathcal A(\Omega)=\inf_x|\Omega\,\triangle\,(x+B)|/\pi$. We prove Theorem~\ref{quant}. The angular estimate below is adapted from a companion paper, in preparation, on nearly incompressible planar elasticity. We give the full argument here. The boundary term involves the trace of the deflection itself, even though its first variation vanishes.

\begin{proof}[Proof of Theorem~\ref{quant}]
Write $K_\tau(m)$ for the integral of the deflection of the disk of area $m$ under the load $1$, and $K_\tau=K_\tau(\pi)$. By \eqref{energy} and scaling the derivative of $K_\tau(m)$ with respect to $m$ is a constant times $\alpha(R)^2$ and increases strictly. So $K_\tau(m)$ is strictly convex, and it is strictly superadditive.

\emph{Functions of finite active area.} We will also use the sharp bound for functions $v\in H^2(\R^2)$ with $|\{v\ne0\}|=m\le\pi$, with the constant for the area $m$. Such functions admit strong $H^2$ approximation by smooth functions of compact support in open sets of area at most $m+o(1)$. First cut off at large distances. In a bounded box containing the support choose a compact subset $D$ of the zero set missing arbitrarily little of that set, on which every sufficiently small centred ball has at least half its area in the zero set, with a common radius bound (density theorem). Multiply by a smooth cutoff that is zero within distance $s$ of $D$ and one beyond $3s$, with derivatives of order $j\le2$ bounded by $C s^{-j}$. The cost in squared $H^2$ norm tends to zero. Indeed, cover the collar by balls of radius $6s$ centred in $D$ with bounded overlap, and use Poincar\'e's inequality twice, first for the gradient and then for the function. This bounds the cost by $C$ times the Hessian mass within distance $6s$ of $D$, which tends to zero by locality. Mollify inside the complement of $D$. Taking the errors to zero proves the assertion.

For nonzero equality the function is, up to multiplication and translation, the disk solution. After normalization the function minimizes the functional under the constraint on the active area. So it solves the plate equation with right side $\operatorname{sign}v$ on the open set $\{v\ne0\}$, by variations there, and the discussion of equality in the proof of Proposition~\ref{integral} applies with $\{v\ne0\}$ in place of $\Omega$ and with these approximations.

\emph{Compactness.} Suppose that the conclusion fails. Take $\tau$ converging in $I$ and fields with $\|\nabla v\|_2=1$ and deficit $o(\mathcal A^2)$, with positive asymmetry. Zero extensions are understood. The fields are bounded in $H^2$ by the area form of Poincar\'e's inequality and the assumed deficit. The parameters in the deficit may first be replaced by their limits at cost $o(1)$. Coercivity is uniform on $I$ by Corollary~\ref{buckling}.

Group unit grid squares in decreasing order of their $H^1$ masses. For $f=v,\partial_1v,\partial_2v$, the sum of $\int |f|^4$ outside the first $N$ squares is $O(1/N)$, by the inequality $\|f\|_4^4\le C\|f\|_2^2\|f\|_{H^1}^2$ on a square. Thus their squared $L^2$ tails are $O(N^{-1/2})$ by the bound for the support, and the $L^1$ tails also tend uniformly to zero. Pass to a diagonal subsequence so that every pair of ranked squares either keeps a constant relative displacement or diverges in distance. Translate once per class of bounded distance, taking weak $H^2$ limits $v_i$ with local strong $H^1$ convergence. Disjoint fixed windows of distinct classes, followed by the tail bound, give
\[
 \sum_i\|\nabla v_i\|_2^2=1,\quad
 \sum_i\int|v_i|=\lim\int|v|,\quad
 \sum_i E_\tau(v_i)\le\liminf E_\tau(v),\quad
 \sum_i m_i\le\pi
\]
at the limiting parameter, where $m_i=|\{v_i\ne0\}|$. For the energy use lower semicontinuity of the Laplacian term and the gradient identity. The last inequality follows by local convergence almost everywhere. Cauchy's inequality bounds the square of the second sum by $\sum_i K_\tau(m_i)\sum_i E_\tau(v_i)$, omitting zero profiles. Thus there is only one nonzero profile, it has the area $\pi$, and equality holds. Convergence is strong in $H^2$ since the Laplacian norms converge. The sets converge in measure to the disk, because $|v|$ is positive inside the disk in the limit and the areas are equal.

\emph{The jump.} Return to the varying parameters and normalize $\int |v|=K_\tau$, which requires only bounded factors bounded away from zero. Translate and choose the sign for maximal $L^2$ correlation with $U$, the positive solution of the disk for the load $1$. Thus $e=v-U\to0$ in $H^2$ and $e\perp\partial_iU$. Indeed correlations converge uniformly to the limiting autocorrelation up to sign and translation, and its absolute maximum is strict away from zero displacement. Write
\[
 E=B\setminus\Omega,\quad F=\Omega\setminus B,\quad m'=|E|=|F|,\quad
 \omega=\Delta U\text{ in }B,\quad A=\omega(1)>0,\quad B_0=\omega'(1)=\tfrac12 .
\]
Extend $\omega$ by $A$ outside. The radial profiles on $\overline B$ vary smoothly and $U\ge c(1-r)^2$ inside, uniformly on $I$, by the formulas for the disk. Set
\[
 T=\Delta e-\omega(\mathbf1_\Omega-\mathbf1_B),\qquad
 t^2=\|\nabla e\|_2^2+\|T\|_2^2 .
\]
Then $0<t\to0$. By integration by parts and completion of the square on $F$ the deficit equals
\begin{align}
 &\|T\|_2^2+\tau\|\nabla e\|_2^2+\int_E(\omega^2-A^2)-2B_0\int_{\partial B}e
 -2\int_F|v|-4\int_B v^- . \label{platejump}
\end{align}
Indeed $\int_B\Delta e=-\int_F\Delta e$ and $\int_B e=-\int_F|v|-2\int_B v^-$.

\emph{Compactness across the rim.} On each fixed ball $\|\partial_\theta e\|_{H^1}\le Ct$. To see this, test the equation for $\Delta\partial_\theta e$ with $\zeta^2\partial_\theta e$ for a smooth radial cutoff $\zeta$. The term with the two indicators is zero: the angular derivative of the test vanishes almost everywhere outside $\Omega$ since $\partial_\theta e=\partial_\theta v$, and the integral of an angular derivative on a circle is zero. Integrate the $T$ term by parts and absorb by Cauchy's inequality. Thus for $g=\partial_r e$ on $b<r<2$, with $b<1$ close enough to one that $\omega>c>0$ there,
\[
 g'=-\omega\mathbf1_E+A\mathbf1_F+R,\qquad
 R=T-g/r-r^{-2}\partial_\theta^2 e,\qquad\|R\|_2\le Ct .
\]
Choose $s$ near $b$ and $s'\in(3/2,2)$ with $\|g(s,\cdot)\|_2+\|g(s',\cdot)\|_2\le Ct$. Along almost every ray integrate from $s$ to the last missing point in $(s,1)$, using a sequence that tends to its essential supremum if necessary. There $g=-U'\ge0$, so the missing length is at most $C(|g(s)|+\int_s^1|R|)$. This also bounds $|g(1)|$ up to a constant. Integrate from one to $s'$ to bound the exterior length by $C(|g(1)|+|g(s')|+\int_1^{s'}|R|)$. Hence both lengths and $\sup_{s<r<s'}|g|$ have angular $L^2$ norm $O(t)$. The same supremum estimate for $\partial_\theta e$ follows from its $H^1$ estimate.

On compact subdisks $|E|$ is locally $O(t^2)$, since $e=-U$ there on $E$ and $\|e\|_2\le Ct$ by Poincar\'e's inequality. Thus $m'=O(t)$, and $e/t$ is locally bounded in $H^2(B)$ by the equation. For each fixed $\delta>0$ we have $|F\setminus B_{1+\delta}|=o(t)$, as one sees by testing $\Delta e=T+A\mathbf1_F$ outside with a radial cutoff that is zero up to $1+\delta/2$ and one after $1+\delta$. Both $\nabla e$ and $T$ vanish off $F$ there, which gives a bound $C_\delta\sqrt{m'}\,t$ (cut off at infinity first). Multiplying $e$ by this cutoff gives a function supported on a set of area $M=o(t)$, by the same estimate at $\delta/2$, with Laplacian norm $O_\delta(t+\sqrt M)$. Its gradient norm is $o(t)$ by Poincar\'e's inequality for its derivatives. Since the collar of width $\delta$ has gradient mass at most $C\delta t^2$ by the supremum estimates, we obtain after extraction
\[
 e/t\to\psi\text{ strongly in }H^1(\R^2),\qquad T/t\rightharpoonup T_0\text{ in }L^2 .
\]
Here strong $L^2$ convergence follows also from the bound for the area of the supports. Both limits vanish off $\overline B$, and $T_0=\Delta\psi$ in $B$ by the local estimate for the missing area. Thus $\psi\in H^2(B)\cap H^1_0(B)$.

\emph{Signs and the boundary term.} In the exterior, $\int_F |v|\le C m'\|\nabla e\|_{2,F}=o(t^2)$ by the embedding of $W^{1,1}$ in $L^2$ there and absorption of the lower-order term for small support. The trace inequality in $W^{1,1}$ of the exterior, applied to $|e|^{3/2}$, gives $\int_{\partial B}|e|^{3/2}=o(t^2)$ by the Cauchy--Schwarz inequality. Inside, with $d=1-r$ and the trace $b_0=e(1,\theta)$,
\[
 v^-\le (|b_0|-cd^2)_+ + (|e-b_0|-cd^2)_+
\]
near the rim for small fixed $c>0$. The first integral is $o(t^2)$ by radial integration. On a collar of width $\delta$ the second one is bounded by $C\int|\partial_r e|^2\le C\delta t^2$ by Hardy's inequality applied to $e-b_0$. Away from the rim $v$ is eventually positive by uniform convergence. Thus $\int_B v^-=o(t^2)$.

On $E$ near the rim $g=-U'=Ad+O(d^2)$ and $\omega^2-A^2=-2B_0 g+O(d^2)$. Also $\int_E d^2=o(t^2)$: away from the rim there are eventually no missing points, and near it $d^2\le Cg^2$ on $E$, so we can use the strong gradient convergence after division by $t$. Let $\chi$ be a smooth radial cutoff that is one near $r=1$ and vanishes for $r>3/2$. Then
$\int_{\partial B}e=-\int_{r>1}\chi g\,\dd r\dd\theta+o(t^2)$ by the exterior $L^1$ estimate. In $\int_E g$ we may likewise replace the polar factor $r$ by one up to $o(t^2)$.

The two terms combine. For almost every fixed $s<1$ near one, after extraction of a subsequence, $g(s,\cdot)/t\to\partial_r\psi(s,\cdot)$ strongly in $L^2$ by Fubini's theorem. On $(s,1)$ integrate $g g'$ and use $\int_E |A-\omega||g|=o(t^2)$. On $(1,3/2)$ integrate $\chi g g'$, using $\|\nabla e\|_{2,F}=o(t)$. The result is
\[
 A\left(\int_E g+\int_{\partial B} e\right)
 =\tfrac12\int_0^{2\pi}g(s,\theta)^2\dd\theta
   +O(\sqrt{1-s}\,t^2)+o_s(t^2).
\]
Indeed the two $g(1)^2$ terms cancel, the cutoff derivative costs $o(t^2)$ and the inner integral of $g R$ costs at most $C\sqrt{1-s}\,t^2$. Divide by $t^2$ and let $s\uparrow1$. Also $\int_B T_0=\lim t^{-1}\int_E(\omega-A)=0$ by the moment bound and $m'=O(t)$. Hence $\partial_n\psi$ has mean zero.

\emph{The disk form.} Dividing \eqref{platejump} by $t^2$ and using $\mathcal A\le2m'/\pi$ gives at the limiting parameter
\[
 \int_B\big((\Delta\psi)^2+\tau|\nabla\psi|^2\big)
 \le \frac{B_0}A\int_{\partial B}(\partial_n\psi)^2 .
\]
The reverse inequality holds for every such $\psi$. In the angular degree $j\ge1$ let $p_j$ be the regular radial solution of $p_j''+p_j'/r-j^2p_j/r^2=\tau p_j$ with $p_j(1)=1$. It exists and is positive on $(0,1]$, since the first Dirichlet eigenvalue in this degree is $j_{j,1}^2\ge j_{1,1}^2$. To minimize at fixed normal derivative, take the function with boundary values zero whose Laplacian in that degree is a multiple of $p_j$. Its derivative at one for the unit multiple is $d_j=\int_0^1 r^{j+1}p_j(r)\dd r$ by Green's formula with $r^j$. It solves the homogeneous plate equation, so clamped variations add strictly positive energy unless they are zero. Integration by parts gives the minimum coefficient $1/d_j$. The Wronskian
$r(p_{j+1}'p_j-p_j'p_{j+1})$ starts at zero and has the derivative $(2j+1)p_jp_{j+1}/r>0$, so $p_{j+1}<p_j$ inside and $d_j$ decreases strictly. The translations $\partial_i U$ solve the problem in degree one with derivative $A$ and boundary Laplacian $B_0$, whence $1/d_1=B_0/A$. The radial mode is clamped. Orthogonality and summation now give equality only for translations. These were removed by the choice of the centre, so $\psi=0$. Equation~\eqref{platejump} forces $\|T\|_2^2=o(t^2)$ as well, contradicting the normalization.
\end{proof}

\section{Remarks}\label{sec:remarks}
\paragraph{Higher dimensions.} This paper does not decide whether the ball is optimal under compression for $n\ge17$. The reduction in Section~\ref{sec:cal} does not depend on the dimension, and what is needed is a function $G$ for which (c) holds. The formula \eqref{G} does not have this property for $n=18$, but this is a limitation of the formula and not a counterexample. In numerical tests for several dimensions up to $50$ we found suitable functions, in which the polynomial in \eqref{G} is replaced by a function of $\ln(a'(R^2/4)/a'(r^2/4))$ that depends on $n$. For the buckling problem Dai, Sun and Zhang \cite{dsz2} give one formula for all large dimensions.

\paragraph{Frequencies.} The results of this paper concern loads. For the fundamental tone, that is, for the quotient of $E_\tau(v)$ and $\int v^2$, the optimality of the ball is proved in all dimensions if $\tau=0$, see the preprint \cite{dsz3} and the references there, and for $\tau>0$ if a first eigenfunction has one sign \cite[Theorem~A]{fl}. Eigenfunctions of variable sign under tension are the subject of the problem \cite{pc}, where partial results are collected.

\paragraph{The computations.} The proof of Lemma~\ref{tensioninequalities} needs a computer only for expanding polynomials with rational coefficients. We do not know a proof of Lemma~\ref{certificate} without a computer.

\paragraph{Other formulations.} The pointwise inequality \eqref{point} has the character of a calibration: the left side differs from the energy density of the plate by a divergence, and the right side is integrated with the closed form \eqref{value}. If one insists on $\Pi=2q$, then the first-order functional is that of a nonlinear membrane, $\int(|\nabla f|^2-\Phi(f))$, and $G$ has to be found from an inverse problem for $\Phi$. At the buckling load in the plane this problem has the linear solution $\Phi(f)=cf^2$ of \cite{tz}.

\section*{Supplementary material}
The following programs accompany the paper.
\begin{itemize}\setlength{\itemsep}{0pt}
\item \texttt{tension.py}: the exact computations for Section~\ref{sec:tension} (sympy and rational arithmetic, a few seconds).
\item \texttt{exact\_zeros.py}: the identities in part (i) of the proof of Lemma~\ref{certificate} (sympy, one second).
\item \texttt{exact\_formulas.py}: an exact check of Lemma~\ref{noether}, of the identity between \eqref{quadratic} and \eqref{normal}, and of the formulas in Section~\ref{sec:zero} and in Lemma~\ref{formulas} (sympy and rational arithmetic, a few seconds).
\item \texttt{certificate.py}: the proof of Lemma~\ref{certificate} in ball arithmetic (python-flint; about $20$ minutes for all dimensions, and $15$ seconds for $n=2$).
\item \texttt{box\_certificate.py}: a second proof of Lemma~\ref{certificate} for $n=2,3$ (python-flint, a few minutes).
\item \texttt{formula\_check.py}: numerical tests of the formulas and negative controls (mpmath, a few seconds).
\end{itemize}

\section*{Declaration on the use of generative AI}
Under the direction of the author, generative AI systems carried out most of the mathematical research for this paper, including the development and checking of the proofs, and most of the literature search and the writing. Claude (Anthropic) found the calibration for the load problem and the proof of Theorem~\ref{main}, and wrote the programs. Codex (OpenAI) proved Theorem~\ref{quant}, gave a first proof of the inequality under compression in dimension three, revised the discussion of equality, and checked the inequalities for tension and compression independently. The computer-assisted inequalities are supported by the reproducible programs listed in the supplementary material.


\begin{thebibliography}{99}\raggedright
\bibitem{ah} D. R. Adams and L. I. Hedberg, \emph{Function Spaces and Potential Theory}, Springer, 1996.
\bibitem{abll} M. S. Ashbaugh, D. Bucur, R. S. Laugesen and R. Leylekian, Fourth order Saint-Venant inequalities: maximizing compliance and mean deflection among clamped plates, \emph{Comm. Math. Phys.} 406 (2025), 256. \href{https://doi.org/10.1007/s00220-025-05439-7}{doi:10.1007/s00220-025-05439-7}.
\bibitem{ray} D. Bucur and R. S. Laugesen, Rayleigh's conjecture for vibrating plates: simpler planar proof and nonlinear extensions, preprint (2026), \href{https://arxiv.org/abs/2610.29840v1}{arXiv:2610.29840v1}.
\bibitem{dsz} G. Dai, Y. Sun and Y. Zhang, Proof of the P\'olya--Szeg\H{o} conjecture up to dimension~47, preprint (2026), \href{https://arxiv.org/abs/2611.15243}{arXiv:2611.15243}.
\bibitem{dsz2} G. Dai, Y. Sun and Y. Zhang, The P\'olya--Szeg\H{o} buckling conjecture in dimensions forty-eight and above, preprint (2026), \href{https://arxiv.org/abs/2612.19973}{arXiv:2612.19973}.
\bibitem{dsz3} G. Dai, Y. Sun and Y. Zhang, Rayleigh's conjecture for clamped plate in dimensions six and higher, preprint (2026), \href{https://arxiv.org/abs/2612.19965}{arXiv:2612.19965}.
\bibitem{fl} P. Freitas and R. Leylekian, Extremal problems for clamped plates under tension, \emph{J. Math. Pures Appl.} (2026), 103867, \href{https://doi.org/10.1016/j.matpur.2026.103867}{doi:10.1016/j.matpur.2026.103867}; cited from \href{https://arxiv.org/abs/2507.07040}{arXiv:2507.07040}.
\bibitem{he} Z. He, Sharp compliance of clamped plates under variable loads, Zenodo (2026), Theorem~1, \href{https://doi.org/10.5281/zenodo.24797578}{doi:10.5281/zenodo.24797578}.
\bibitem{ibr} S. A. M. Ibrahim, Sharp compliance inequalities for clamped plates on spherical and Euclidean domains, preprint, Zenodo (2026), \href{https://doi.org/10.5281/zenodo.25596165}{doi:10.5281/zenodo.25596165}.
\bibitem{arb} F. Johansson, Arb: efficient arbitrary-precision midpoint-radius interval arithmetic, \emph{IEEE Trans. Comput.} 66 (2017), 1281--1292. \href{https://doi.org/10.1109/TC.2017.2690633}{doi:10.1109/TC.2017.2690633}.
\bibitem{ps} G. P\'olya and G. Szeg\H{o}, \emph{Isoperimetric Inequalities in Mathematical Physics}, Annals of Mathematics Studies 27, Princeton University Press, 1951.
\bibitem{talenti} G. Talenti, Elliptic equations and rearrangements, \emph{Ann. Scuola Norm. Sup. Pisa Cl. Sci.} (4) 3 (1976), 697--718.
\bibitem{tz} Q. Tang and H. Zhang, Proof of the planar P\'olya--Szeg\H{o} buckling conjecture, \href{https://hexagonmath.org/pdf/2612.02392v1}{working paper, 2026}.
\bibitem{pc} X. Zhang and Z. Cui, Does the ball minimize the fundamental clamped-plate frequency under every positive tension?, Physics Commons, problem PC-91269 (2026), \url{https://github.com/OpenRSI-Foundation/physics-commons/issues/11396}.
\bibitem{zh} S. Zhang, The first clamped buckling load in every dimension: a nonlinear rearrangement proof of the P\'olya--Szeg\H{o} inequality, with equality cases, preprint, Zenodo (2026), \href{https://doi.org/10.5281/zenodo.25223647}{doi:10.5281/zenodo.25223647}.
\end{thebibliography}
\end{document}